\documentclass[sigconf,nonacm]{acmart}
\usepackage[utf8]{inputenc}
\setcopyright{none}
\usepackage{etoolbox}
\makeatletter
\patchcmd{\@secfont}{\MakeTextUppercase}{}{}{}
\makeatother

\newcommand{\preprintvenue}{Proceedings}
\newcommand{\preprintfooter}{%
  \par\vskip 5pt\hrule height 0.4pt\relax
  \vskip 3pt\noindent\textit{AAMAS '27, Hanoi, Vietnam}\par}
\newcommand{\preprintreference}{%
  \par\vskip 5pt\noindent
  \begin{minipage}{\columnwidth}
    \small
    \textbf{ACM Reference Format:}\par
    Xiaoli Han, Zhen Xu, Xiaolin Xu, and Donghao Zhu. 2027.
    Retained and Decaying Demand: Tight Guarantees for Online Matching with Public Decay Schedules.
    Accepted for publication in the \textit{\preprintvenue{} of the 26th
    International Conference on Autonomous Agents and Multiagent Systems
    (AAMAS~'27)}, May~3--7, 2027, Hanoi, Vietnam.
  \end{minipage}\par\newpage}

\usepackage{amsmath,booktabs,array}
\newtheorem{theorem}{Theorem}
\newtheorem{lemma}{Lemma}
\newtheorem{proposition}{Proposition}
\newtheorem{corollary}{Corollary}
\theoremstyle{definition}
\newtheorem{definition}{Definition}

\theoremstyle{remark}
\newtheorem{remark}{Remark}
\newcommand{\OPT}{\mathrm{OPT}}
\newcommand{\DARC}{\textsc{Darc}}
\newcommand{\E}{\mathbb{E}}
\DeclareMathOperator{\MWM}{MWM}
\newcommand{\SuppRef}[1]{\ref{#1}}
\newcommand{\MainRef}[1]{\ref{#1}}

\newcommand{\StartSupplement}{%
  \appendix
  \setcounter{theorem}{0}\renewcommand{\thetheorem}{\Alph{section}.\arabic{theorem}}%
  \setcounter{lemma}{0}\renewcommand{\thelemma}{\Alph{section}.\arabic{lemma}}%
  \setcounter{proposition}{0}\renewcommand{\theproposition}{\Alph{section}.\arabic{proposition}}%
  \setcounter{corollary}{0}\renewcommand{\thecorollary}{\Alph{section}.\arabic{corollary}}%
  \setcounter{definition}{0}\renewcommand{\thedefinition}{\Alph{section}.\arabic{definition}}%
  \setcounter{assumption}{0}\renewcommand{\theassumption}{\Alph{section}.\arabic{assumption}}%
  \setcounter{remark}{0}\renewcommand{\theremark}{\Alph{section}.\arabic{remark}}%
  \setcounter{equation}{0}\renewcommand{\theequation}{\Alph{section}.\arabic{equation}}%
  \setcounter{figure}{0}\renewcommand{\thefigure}{S\arabic{figure}}%
  \setcounter{table}{0}\renewcommand{\thetable}{S\arabic{table}}%
  \renewcommand{\theHtheorem}{supp.\Alph{section}.\arabic{theorem}}%
  \renewcommand{\theHlemma}{supp.\Alph{section}.\arabic{lemma}}%
  \renewcommand{\theHproposition}{supp.\Alph{section}.\arabic{proposition}}%
  \renewcommand{\theHcorollary}{supp.\Alph{section}.\arabic{corollary}}%
  \renewcommand{\theHdefinition}{supp.\Alph{section}.\arabic{definition}}%
  \renewcommand{\theHassumption}{supp.\Alph{section}.\arabic{assumption}}%
  \renewcommand{\theHremark}{supp.\Alph{section}.\arabic{remark}}%
  \renewcommand{\theHequation}{supp.\Alph{section}.\arabic{equation}}%
  \renewcommand{\theHfigure}{supp.\arabic{figure}}%
  \renewcommand{\theHtable}{supp.\arabic{table}}%
}

\title{Retained and Decaying Demand: Tight Guarantees for Online Matching with Public Decay Schedules}
\author{Xiaoli Han}
\affiliation{%
  \department{Business School}
  \institution{Nanjing University}
  \city{Nanjing}
  \country{China}}
\email{xiaolihan5-c@my.cityu.edu.hk}

\author{Zhen Xu}
\affiliation{%
  \department{Department of Operations and Supply Chain Management}
  \institution{University of Liverpool Management School}
  \city{Liverpool}
  \country{United Kingdom}}
\email{Zhen.Xu@liverpool.ac.uk}

\author{Xiaolin Xu}
\affiliation{%
  \department{School of Business}
  \institution{Nanjing University}
  \city{Nanjing}
  \state{Jiangsu}
  \country{China}}
\email{xuxl@nju.edu.cn}

\author{Donghao Zhu}
\authornote{The authors are listed alphabetically by family name. 
Xiaoli Han, Zhen Xu, and Donghao Zhu contributed equally to this work and share first authorship. 
Donghao Zhu is the corresponding author.\preprintfooter}
\affiliation{%
  \department{Institute of Business Sciences}
  \institution{University of Tsukuba}
  \city{Bunkyo-ku}
  \state{Tokyo}
  \country{Japan}}
\affiliation{%
  \institution{University of Tokyo Market Design Center}
  \city{Bunkyo-ku}
  \state{Tokyo}
  \country{Japan}}
\email{zhu.donghao.gt@u.tsukuba.ac.jp}

\begin{document}

\begin{abstract}
\small

% BEGIN sections/abstract
AI platforms often allocate scarce capacity while requests remain queued but
lose value.  We study this retained-but-decaying primitive in adversarial,
edge-weighted bipartite matching over $T$ batches.  Future demand,
compatibility, and edge scales are unknown; a public decay schedule and every
arrived edge's complete value path are known.  Decay-Aware Randomized Cutoff
(DARC) converts the one-step losses $1-\delta_t$ into cutoff probabilities and
then computes a maximum-weight matching on the revealed graph.  It needs
neither an arrival law nor an ex-ante value range.  We prove the exact
all-policy minimax ratio
$\Gamma=[1+\sum_{t<T}(1-\delta_t)]^{-1}$ on the unrestricted finite-scale
class, using fixed inputs chosen by an oblivious adversary before the private
seed.  We then quantify how realistic platform-side information changes this
boundary.  If arrivals are publicly restricted to
$S=\{s_1<\cdots<s_m\}$, a support-aware cutoff has the exact minimax value
$\Gamma_S=[1+\sum_{j<m}(1-\Delta_{s_j:s_{j+1}})]^{-1}\geq\Gamma$.
Endpoint-disjoint compatibility components decompose exactly: the global
value is the minimum component value, enabling component-specific cutoffs.
For two stages and one supply vertex, a positive base-value range
$[m,B]$ yields, for $\delta<1$, the exact frontier
$(1-\delta m/B)/(2-\delta-m/B)$; at $\delta=1$ the value is one.  A cap
without a positive lower bound does not improve $1/(2-\delta)$.  Finally, an interval envelope for revealed
paths collapses to its lower retention endpoint.  These results separate what
is gained from known decay, arrival support, topology, and value scale, and
provide a distribution-free certificate that can complement learned
allocation policies.
% END sections/abstract

\end{abstract}
\maketitle
\preprintreference

% BEGIN sections/introduction
\section{Introduction}
\label{sec:introduction}

Online platforms often allocate scarce capacity before all requests are
known.  During a short ride-hailing or delivery epoch, an unmatched order may
remain serviceable while cancellation risk, promised-time penalties, or
food-quality loss reduce the welfare of serving it.  A recommendation or
language-model query may likewise remain queued while conversion or response
utility falls with latency \citep{XuXu2026GigPriority,ZhangEtAl2025RAGRouter}.
This \emph{retained-but-decaying} demand creates a choice absent from
immediate matching: act now to protect a known value, or preserve supply for
unseen future competition.

Learned dispatch and routing systems estimate pair scores and optimize average
performance under logged or simulated demand
\citep{ZhangEtAl2024NondBREM,ZhangEtAl2025RAGRouter}.  We ask a complementary
worst-case question: conditional on published latency-value curves, what can
the matching layer guarantee on every finite arrival sequence?  A learned
model may supply edge scales and trajectories; our policy offers a
distribution-free allocation certificate rather than a replacement for
learning.

Fix a finite nonempty supply set $U$, horizon $T$, and public
$\boldsymbol\delta\in[0,1]^{T-1}$.  The oblivious adversary fixes the
deterministic tuple $I=((V_t)_{t\leq T},E,b)$: pairwise-disjoint finite demand
batches, their bipartite edges, and finite nonnegative base values.  For an
edge arriving in $V_s$,
\begin{equation}
  w_e(k)=b_e\Delta_{s:k},
  \qquad
  \Delta_{s:k}:=\prod_{r=s}^{k-1}\delta_r,
  \quad k\geq s.
  \label{eq:intro-exact-decay}
\end{equation}
The policy is fixed before $I$, and $I$ is fixed before the independent
private seed.  At stage $t$, the complete realized neighborhood and base value
of every $v\in V_t$ are revealed, hence so is each arrived edge's remaining
path; future identities, edges, and values remain unknown.  No arrival
probability model or prior value distribution is assumed.  If only the public
envelope
$\underline\delta_t w_e(t)\leq w_e(t+1)\leq
\overline\delta_t w_e(t)$ is imposed, Proposition~\ref{prop:interval-collapse}
shows that the minimax value is simply
$\Gamma(\underline{\boldsymbol\delta})$.  Thus worst-case interval uncertainty
does not require alternating retention; the nontrivial fixed-schedule
uncertainty is future competition.

Decay-Aware Randomized Cutoff (DARC) sets
\begin{align*}
 \Gamma(\boldsymbol\delta)
 &=\left(1+\sum_{t=1}^{T-1}(1-\delta_t)\right)^{-1},\\
 \Pr(K=t)&=\Gamma(1-\delta_t)\quad(t<T),
 &\Pr(K=T)&=\Gamma.
\end{align*}
waits until $K$, and computes one maximum-weight matching on pending demand.
The law uses only the public schedule, not a forecast of $(V_t)$,
neighborhoods, or $b_e$.  It equalizes the expected retained fraction of
every offline benchmark edge, regardless of its arrival stage.

Our first main result is the all-policy identity
\[
  \sup_{\mathcal A\in\Pi(U,T,\boldsymbol\delta)}
  \inf_{\substack{I\in\mathfrak I_T^\infty(U,\boldsymbol\delta)\\
                  \OPT(I)>0}}
  \frac{\mathbb E_R[\mathcal A(I;R)]}{\OPT(I)}
  =\Gamma(\boldsymbol\delta).
\]
DARC gives the lower bound pointwise.  The reverse inequality uses
deterministic shared-prefix inputs of arbitrary finite scale, selected from
the policy's action law but never from its realized action or seed.

We also determine how three kinds of platform knowledge change the guarantee.
If arrivals can occur only at a nonempty public set
$S=\{s_1<\cdots<s_m\}$, Theorem~\ref{thm:arrival-support} gives the exact
all-policy value
\[
 \Gamma_S=
 \left[1+\sum_{j=1}^{m-1}
   \bigl(1-\Delta_{s_j:s_{j+1}}\bigr)\right]^{-1}\geq\Gamma.
\]
Thus certified empty periods can be compressed rather than paid for
transition by transition.  If a public compatibility support separates into
endpoint-disjoint components and the admissible class factors across them,
Theorem~\ref{thm:component-decomposition} shows that the global minimax value
is the minimum component value; separate cutoffs can exploit different
arrival windows.  Finally, with two stages and one supply vertex,
Theorem~\ref{thm:two-stage-range} gives the exact effect of a public positive
value range $[m,B]$.  For $\delta<1$ the ratio is
$(1-\delta m/B)/(2-\delta-m/B)$, increasing from the unrestricted boundary
to one; for $\delta=1$ the value is one.

Our contributions are fourfold.  First, we give a fully specified
information structure for persistent demand, complete on-arrival path
revelation, nonanticipating policies, and an oblivious adversary.  Second, a
trajectory-profile program is exact among input-independent one-snapshot
policies, and exact decay yields DARC in closed form.  Third, we prove the
all-policy minimax theorem and the new arrival-support, component-decomposition,
and dynamic-range frontiers, making explicit which assumptions are responsible
for tightness.  Fourth, Table~\ref{tab:classical-comparison} reports exact
competitive ratios for all same-model baselines in one visible comparison.
We also establish the interval endpoint collapse, a ratio-of-expectations
certificate under any exogenous arrival law, and computational audits.  Full
coupling and structural proofs appear in the supplement.

% END sections/introduction

% BEGIN sections/related_work
\section{Related Work}
\label{sec:related}

\paragraph{Immediate and learning-augmented matching.}
Classical adversarial online bipartite matching and batched variants commit
demand at arrival
\citep{KarpVaziraniVazirani1990,FengNiazadeh2021Batching,
FengNiazadeh2022BatchingFull}.  Recent AAAI and NeurIPS work adds class or
long-run fairness
\citep{HosseiniEtAl2023ClassFairness,MaXu2024DynamicFairness}, while advice
and learning-augmented models trade robustness against consistency
\citep{JinMa2022Advice,JinMa2024AdviceExpanded,
ChooJinShin2025LearningAugmented}.  These models still allocate or discard an
online vertex at its decision stage.  Here unmatched demand persists, so the
same revealed edge can be reconsidered later at a different known value.  A
zero suffix recovers immediate expiration, whereas our exact
positive-retention theorem concerns a genuinely persistent class.

\paragraph{Stochastic departures and impatient markets.}
Models of patient or impatient markets typically make an endpoint disappear
or impose a holding cost, under stochastic arrivals, random sojourns, or
learned patience distributions
\citep{LiWangYan2023AAAI,LiWangYan2026OR,KakimuraZhu2026,
AveklourisEtAl2025Impatient,LiuWardZhang2026DataDriven,
YangVarmaYing2025TwoSided}.  In our main class, every demand identity remains
feasible to a common horizon; instead, the reward of the same revealed edge
decreases along a known path, and future competition is adversarial rather
than i.i.d.  Thus our result is a deterministic soft-value counterpart, not a
generalization of hidden stochastic abandonment.  Known deterministic
deadlines can be represented by zero suffixes, but the public multiplicative
subclass does not encode heterogeneous hidden lifetimes.  Fully online matching
likewise exposes vertex arrival and deadline events, but typically keeps
compatibility values static under a cardinality objective
\citep{HuangEtAl2018FullyOnline}.

\paragraph{Active-edge decay and deferred matching.}
The closest direct predecessor is edge-weighted online windowed matching
\citep{AshlagiEtAl2023Windowed}.  Its principal model has static weights and
finite activity windows; the long version gives a decaying-weight
counterexample for Postponed Greedy
\citep{AshlagiEtAl2019Windowed}.  That construction shows that ignoring
active-edge decay can defeat a particular policy, but does not characterize
the optimal ratio when each revealed path is known.  A broader
period-indexed framework permits decaying rewards and reusable or network
resources \citep{SimchiLeviZhengZhu2025}, but its request reductions use an
immediate accept/reject decision.  Work on additive matching delay or holding
cost studies a different objective
\citep{MariEtAl2023Delays,BaccaraLeeYariv2020}, and partially patient or
decentralized markets use different commitment and information structures
\citep{GolrezaeiYao2026,AgarwalColeTao2021}.  Dynamic-reward assignment also
studies time-varying rewards and consumption, but commits the current request
immediately \citep{ZhouEtAl2021Dynamic}.  The core model's distinguishing boundary is the
conjunction of deferred matching, one-shot supply, a complete path
revealed for every arrived edge, and adversarially unknown future conflicts.

% END sections/related_work

% BEGIN sections/model
\section{Model}
\label{sec:model}

Write $[T]=\{1,\ldots,T\}$.  Fix a finite horizon $T\geq1$, a finite
nonempty set $U$ of unit-capacity supply vertices, and a public schedule
$\boldsymbol\delta=(\delta_1,\ldots,\delta_{T-1})\in[0,1]^{T-1}$.  These are
problem parameters, known before a policy is selected; they are not part of
the adversary's later input choice.  Put
\[
 \Delta_{s:k}:=\prod_{r=s}^{k-1}\delta_r,
 \qquad \Delta_{s:s}:=1.
\]

\begin{definition}[Exact-decay online instance]
\label{def:instance}
For fixed $(U,T,\boldsymbol\delta)$, a deterministic instance is
\[
 I=\bigl((V_t)_{t\in[T]},E,b\bigr).
\]
The $V_t$ are finite pairwise-disjoint demand sets, with
$V=\mathbin{\dot\bigcup}_{t\in[T]}V_t$; $E\subseteq U\times V$; and
$b:E\to\mathbb R_{\geq0}$ assigns a finite base value to every edge.  For
$v\in V_t$ and $e=(u,v)$, let $a(v)=a(e)=t$.  The value of $e$ at any
$k\in\{a(e),\ldots,T\}$ is the pre-specified quantity
\begin{equation}
 w_e^I(k)=b_e\Delta_{a(e):k}.
 \label{eq:known-trajectory}
\end{equation}
We call this record $\boldsymbol\delta$-consistent and denote the class of all
such inputs by $\mathfrak I_T^\infty(U,\boldsymbol\delta)$.  The superscript
$\infty$ means that the class has no common value cap: equivalently it is the
union over all finite $B$ of the subclasses satisfying $b_e\leq B$ for every
edge.  Every individual instance, graph, and value is nevertheless finite.
The full problem record is $(U,T,\boldsymbol\delta;I)$, where the semicolon
separates public parameters from the adversarial input.

The sets $V_t$ contain demand \emph{identities}: every identity arrives
exactly once, although several identities may have the same observable type.
For readability, write
$N_I(v):=\{u\in U:(u,v)\in E(I)\}$ for the realized neighborhood of $v$.
Neither a future identity nor its realized neighborhood is public in the core
model.
\end{definition}

\begin{definition}[Batch revelation, history, and feasible action]
\label{def:history-action}
Let
\[
\begin{aligned}
 E_t&:=\{(u,v)\in E:v\in V_t\},\\
 B_t(I)&:=(V_t,E_t,b|_{E_t}),\\
 E_{\leq t}&:=\bigcup_{s\leq t}E_s .
\end{aligned}
\]
At the beginning of stage $t$, the entire predetermined batch $B_t(I)$ is
revealed simultaneously, before any stage-$t$ action.  Revealing $b_e$ also
reveals the entire path in \eqref{eq:known-trajectory}; future batches are not
revealed.  In particular, $E_t$ reveals the complete realized neighborhood
$N_I(v)$ of every $v\in V_t$; no additional edge incident to that identity is
introduced later.  The core adversarial model assigns no probability law to
$(V_t)$, $E$, or $b$.

A set $M\subseteq E$ is a matching when any two distinct
$(u,v),(u',v')\in M$ satisfy $u\neq u'$ and $v\neq v'$.  Write $U(M)$ and
$V(M)$ for its endpoint sets and
$M_{<t}:=\bigcup_{s<t}M_s$.  Immediately after the reveal, define
\[
 F_t:=U\setminus U(M_{<t}),\qquad
 Q_t:=\Bigl(\bigcup_{s\leq t}V_s\Bigr)\setminus V(M_{<t}),
\]
and the observable history
\[
\begin{aligned}
 h_t={}&(B_1,M_1,\ldots,B_{t-1},M_{t-1},\\
       &\hphantom{(}B_t;F_t,Q_t).
\end{aligned}
\]
The final two components are determined by the preceding record but display
the resource state explicitly.  The feasible action set is
\[
 \mathcal M(h_t):=
 \{M\subseteq E_{\leq t}\cap(F_t\times Q_t):M\text{ is a matching}\}.
\]
Because $M_t$ uses only $F_t\times Q_t$, the cumulative set
$\bigcup_{s\leq t}M_s$ is also a matching: no endpoint is ever selected twice.
Let $\mathcal H_t(U,T,\boldsymbol\delta)$ contain every such history generated
by a prefix of some $I\in\mathfrak I_T^\infty(U,\boldsymbol\delta)$ and
arbitrary feasible earlier actions.  This is one history space shared across
inputs.  Thus unmatched demand persists to the common horizon, both endpoints
of a committed edge leave permanently, and there is no additional per-stage
throughput constraint.  The reward and clairvoyant offline benchmark are
\begin{equation}
\begin{aligned}
 W_I(M_{1:T})
   &=\sum_{t=1}^T\sum_{e\in M_t}b_e\Delta_{a(e):t},\\
 \OPT(I)
   &=\max\bigl\{W_I(M_{1:T}):
       M_t\in\mathcal M(h_t)\ \forall t\in[T]\bigr\}.
\end{aligned}
\label{eq:offline-definition}
\end{equation}
\end{definition}

\begin{definition}[Nonanticipating policy and oblivious adversary]
\label{def:policy-adversary}
A deterministic policy is a sequence of maps satisfying
\[
 \pi_t(h_t)\in\mathcal M(h_t)
 \qquad(h_t\in\mathcal H_t(U,T,\boldsymbol\delta)).
\]
A randomized policy $\mathcal A\in\Pi(U,T,\boldsymbol\delta)$ is represented
by measurable maps $\pi_t(h_t,R)\in\mathcal M(h_t)$, where one master seed
$R\sim\operatorname{Unif}[0,1]$ encodes all private randomness and internal
state.  These maps are fixed on the common history spaces before an input is
chosen.  Hence prefix-identical inputs and the same seed induce identical
actions; this uniform history-to-action property is nonanticipation.  Write
$\mathcal A(I;R)$ for the resulting reward.

After observing the maps and their randomization law, an oblivious adversary
chooses one deterministic
$I\in\mathfrak I_T^\infty(U,\boldsymbol\delta)$.  The whole tuple
$((V_t),E,b)$ is fixed before, and independently of, the realized seed $R$;
only then is $R$ sampled.  During execution the adversary merely reveals the
already fixed batches in order.  It cannot choose $B_{t+1}$ from a realized
cutoff, action, or seed.
\end{definition}

\begin{table}[t]
\centering
\scriptsize
\setlength{\tabcolsep}{2.2pt}
\renewcommand{\arraystretch}{1.04}
\begin{tabular}{@{}
  >{\raggedright\arraybackslash}p{.22\columnwidth}
  >{\raggedright\arraybackslash}p{.38\columnwidth}
  >{\raggedright\arraybackslash}p{.33\columnwidth}@{}}
\toprule
Object & Before stage 1 & Stage-$t$ status \\
\midrule
$U,T,\boldsymbol\delta$ & Public before policy choice & Fixed and unchanged \\
Future $V_t,N_I(v)$ & Fixed by adversary, hidden & Revealed for $v\in V_t$ \\
$b_e$ and its path & Hidden before $a(e)$ & Revealed at $a(e)$ \\
$R$ (hence $K$) & Law public; realization absent & Private; independent of $I$ \\
\bottomrule
\end{tabular}
\caption{Information boundary.  The core model has no arrival or value
distribution; randomness is the algorithm's private seed only.}
\label{tab:information-boundary}
\end{table}

The resulting order is
\begin{equation}
\begin{aligned}
 (U,T,\boldsymbol\delta)
 &\longrightarrow \mathcal A\in\Pi(U,T,\boldsymbol\delta)\\
 &\longrightarrow I\in\mathfrak I_T^\infty(U,\boldsymbol\delta)\\
 &\longrightarrow R
 \longrightarrow (B_1,M_1,\ldots,B_T,M_T).
\end{aligned}
\label{eq:quantifier-order}
\end{equation}
Accordingly,
\begin{equation}
 \operatorname{CR}(\mathcal A;U,T,\boldsymbol\delta)
 :=\inf_{\substack{I\in\mathfrak I_T^\infty(U,\boldsymbol\delta)\\
                    \OPT(I)>0}}
 \frac{\mathbb E_R[\mathcal A(I;R)]}{\OPT(I)}.
 \label{eq:competitive-definition}
\end{equation}
The infimum need not be attained because the class has no common scale cap.
All expectations in \eqref{eq:competitive-definition} are therefore over
$R$ only, not over arrivals, neighborhoods, or values.

For the trajectory-profile result in Section~\ref{sec:algorithm}, the same
chronology permits an arbitrary finite nonnegative path
$(w_e(a(e)),\ldots,w_e(T))$ to replace $b_e$ in $B_{a(e)}$; that complete path
is revealed on arrival, and the summand in \eqref{eq:offline-definition}
becomes $w_e(t)$.  Let $P_e=\max_{k\geq a(e)}w_e(k)$.  The exact class above
is the common multiplicative subclass and has $P_e=b_e$.  Form the union graph
$G^\cup(I)=(U,V,E)$ with edge weights $P$.

\begin{lemma}[Peak-value benchmark]
\label{lem:opt-union}
\[
 \OPT(I)=\MWM(G^\cup(I),P).
\]
\end{lemma}

Indeed, the edges used by any feasible schedule form one matching and each
earns at most its peak.  Conversely, the edges of a union-graph matching are
disjoint, so each may be executed at a known peak stage; unlimited within-stage
throughput makes those executions feasible.

\paragraph{Assumptions behind the tight equality.}
Theorem~\ref{thm:main} uses exactly the model above: a fixed common public
schedule, finite batches (empty batches allowed) and nonnegative values, persistent unit-demand
vertices, one-use unit supply, integral irrevocable matching, no per-stage
throughput cap, a seed-independent deterministic input, and clairvoyant OPT
under the same feasibility constraints.  Its original upper-bound proof uses
arbitrarily large finite scales; DARC's lower bound does not.  A separate
bounded construction in Supplementary Section~\SuppRef{app:cap-only}
proves the same value under a cap without a positive floor.
The general-horizon equality is not claimed for adaptive adversaries,
abandonment, reusable supply, or a fixed positive dynamic range.
Section~\ref{subsec:current-observation} treats hidden future paths with a
certified lower envelope; Section~\ref{subsec:two-stage-frontier}
establishes the exact finite-range exception for two stages and one supply vertex.

\paragraph{Optional platform-side information.}
A compatibility skeleton, arrival window, cap, or stochastic prior restricts
or averages the instances above but is not needed to execute DARC.  Its
pointwise guarantee survives every deterministic restriction.  Our equality
proof also survives whenever the restricted class contains the one-supply
hard family; this is a sufficient condition, not a claimed characterization.
Section~\ref{subsec:public-structure} gives sharper positive results: public
empty stages admit an exact improved minimax value, endpoint-disjoint
compatibility components decompose, and a positive value floor improves the
one-supply two-stage frontier.

% END sections/model

% BEGIN sections/algorithm
\section{Algorithm Design}
\label{sec:algorithm}

\subsection{From a known trajectory to a decision}
\label{subsec:trajectory-design}

For a revealed edge $e$, let
\[
\begin{aligned}
 P_e&=\max_{\tau\geq a(e)}w_e(\tau),\\
 \widehat w_e(k)&=\max_{\tau\geq k}w_e(\tau),\qquad
 r_e(k)=\widehat w_e(k)/P_e;
\end{aligned}
\]
discard $P_e=0$.  Let $\mathcal C$ be a finite
public catalog of normalized profiles and arrival stages, containing a
one-supply sole-edge input for each profile.  An input-independent one-snapshot
policy draws $K\sim q$ before stage 1, waits through $K-1$, and at $K$ computes
an MWM of revealed edges using weights $\widehat w_e(K)$.  It then internally
commits to that matching, rejects later edges using its endpoints, and executes
each selected edge at a suffix peak.  Choose $q$ from
\begin{equation}
 \rho_{\mathcal C}
 =\max_{q\geq0:\,\sum_kq_k=1}
   \min_{(s,r)\in\mathcal C}\sum_{k=s}^{T}q_kr(k).
 \label{eq:trajectory-lp}
\end{equation}

\begin{proposition}[Trajectory-profile guarantee]
\label{prop:trajectory-profile}
This policy is $\rho_{\mathcal C}$-competitive on arbitrary bipartite graphs
with catalog trajectories, and the value is exact among input-independent
one-snapshot policies.
\end{proposition}

Lemma~\ref{lem:opt-union} supplies the arrived-edge witness for the lower
bound; a one-edge catalog instance supplies the reverse inequality.  The full
argument is in Supplementary Section~\SuppRef{app:proofs}.

\subsection{Closed form for exact known decay}
\label{subsec:darc-design}

Under \eqref{eq:known-trajectory}, the peak of an old edge is its current
value: $\widehat w_e(k)=w_e(k)$, and a stage-$s$ profile satisfies
$r_s(k)=\Delta_{s:k}$.  Hence \eqref{eq:trajectory-lp} becomes
\begin{equation}
  \max_{q\geq0:\,\sum_kq_k=1}\ \min_{s\in[T]}L_s(q),
  \qquad
  L_s(q):=\sum_{k=s}^{T}q_k\Delta_{s:k}.
  \label{eq:design-maxmin}
\end{equation}
Here $L_s(q)$ is the exact expected retained fraction of a benchmark edge
arriving at $s$; cutoffs before $s$ earn zero.

The known trajectory gives the recursion
$L_s=q_s+\delta_sL_{s+1}$ and $L_T=q_T$.  Eliminating $q$ yields
\begin{equation}
  1=L_1+\sum_{s=2}^{T}(1-\delta_{s-1})L_s.
  \label{eq:design-budget}
\end{equation}
The largest possible minimum coefficient is therefore
\begin{equation}
  \Gamma(\boldsymbol\delta)
  =\left(1+\sum_{t=1}^{T-1}(1-\delta_t)\right)^{-1}.
  \label{eq:gamma}
\end{equation}
Equalizing every $L_s$ at $\Gamma$ gives the unique cutoff law
\begin{equation}
  q_t=\Gamma(1-\delta_t)\quad(t<T),
  \qquad q_T=\Gamma.
  \label{eq:darc-law}
\end{equation}

\paragraph{Interpreting the equalization.}
A sole edge arriving at stage $s$ isolates the coefficient $L_s(q)$:
the policy earns nothing if its cutoff precedes $s$, and otherwise receives
the corresponding retained value.  Thus each possible arrival stage supplies
one constraint in the design program.  The budget identity combines these
constraints without referring to the graph or edge scales.  DARC balances
them so that an early arrival exposed to several losses and a late arrival
exposed to fewer losses receive the same expected fraction of their peak
values.  This explains why the cutoff law can be selected before any demand
is observed.

\paragraph{No arrival forecast is used.}
Equation~\eqref{eq:darc-law} depends only on $(T,\boldsymbol\delta)$; it is not
a forecast of vertices, compatibility, or values.  At $K$, DARC solves a
deterministic MWM on the graph and current weights revealed through $K$.
No ex-ante range or distribution for $b_e$ is needed, but its exact value must
be revealed at arrival; observing only a signal defines a different
partial-information problem.

Equation~\eqref{eq:darc-law} is the information-to-action map at the core of
the algorithm.  The exact known loss across transition $t$ is
$1-\delta_t$, and DARC puts cutoff mass directly in proportion to that loss.
Equivalently, conditional on not having stopped before $t$, its hazard is
\begin{equation}
 \begin{aligned}
 h_t&=\Pr(K=t\mid K\geq t)\\
    &=\frac{1-\delta_t}
      {1+\sum_{r=t}^{T-1}(1-\delta_r)},\quad t<T,\\
 h_T&=1.
 \end{aligned}
 \label{eq:darc-hazard}
\end{equation}
Thus $\delta_t=1$ creates zero stopping mass, while a sharp known value cliff
creates a larger probability of matching before that cliff.  The terminal
atom preserves capacity for unknown late arrivals.

\subsection{The DARC policy}

Decay-Aware Randomized Cutoff (\DARC{}) samples $K$ from
\eqref{eq:darc-law} before demand arrives, keeps supply unused before $K$,
and then computes one exact maximum-weight matching on all pending demand.

\begin{figure}[b]
\centering
\fbox{\begin{minipage}{.94\columnwidth}
\textbf{Trajectory-driven DARC}

\smallskip
\textbf{Input:} horizon $T$ and public exact schedule
$\boldsymbol\delta$.

\smallskip
\textbf{1.} Set
$\Gamma\leftarrow[1+\sum_{t<T}(1-\delta_t)]^{-1}$.

\textbf{2.} Sample $K$ with
$\Pr(K=t)=\Gamma(1-\delta_t)$ for $t<T$ and $\Pr(K=T)=\Gamma$.

\textbf{3.} Before $K$, retain all demand and leave supply unused.

\textbf{4.} At $K$, commit a maximum-weight matching of the active graph.
\end{minipage}}
\caption{DARC uses the public loss schedule to choose one matching stage.}
\Description{Pseudocode for DARC: compute Gamma from the public decay schedule, sample one cutoff, retain demand until that stage, and commit a maximum-weight matching.}
\label{alg:darc}
\end{figure}

Core \DARC{} stops after its cutoff matching.  A deployment may use any
feasible residual policy on unused supply afterward; nonnegative residual
reward cannot weaken the theorem.  With rational finite encodings and an exact MWM routine, both variants are
polynomial time; the abstract results otherwise assume an exact MWM oracle.

A cutoff routine attaining a $\beta$ fraction of the active-graph optimum,
deterministically or in conditional expectation, gives
$\beta\Gamma\OPT$ expected reward by the same witness
(Supplementary Section~\SuppRef{app:proofs}).  Exact minimax equality
continues to use an exact matching routine.

\subsection{Current observations and uncertain future paths}
\label{subsec:current-observation}

The general trajectory-profile policy uses on-arrival path revelation
to compute suffix peaks and schedule execution.  Exact-decay DARC
uses only the public schedule to draw $K$ and the true current weights of
arrived edges to match at $K$.  It does not receive paths or values of
future demand.  In the core model, one revealed base value and the common
schedule determine an arrived edge's path; separate forecasts are unnecessary.

There is also a weaker-information variant.  Keep all matching and
oblivious-input constraints, but reveal only current weights, leaving future
paths hidden.  Suppose a public vector
$\underline{\boldsymbol\delta}\in[0,1]^{T-1}$ certifies
\[
 w_e(t+1)\geq\underline\delta_t w_e(t)
 \quad(t\geq a(e),\ t<T).
\]
Paths are finite, nonnegative, and fixed before the seed; they need not be
nonincreasing.

\begin{proposition}[Current-observation guarantee]
\label{prop:current-observation}
DARC calibrated to $\underline{\boldsymbol\delta}$ guarantees
$\Gamma(\underline{\boldsymbol\delta})\OPT$ in expectation using only
current weights.  On the unrestricted finite-scale class, this is the
all-policy minimax value.
\end{proposition}

For each edge executed by OPT at $\tau_e$, the witness at cutoff $k$ uses
only OPT edges with $\tau_e\leq k$.  Their endpoints are still free for
DARC, and the lower envelope retains at least
$w_e(\tau_e)\prod_{t=\tau_e}^{k-1}\underline\delta_t$.
Equalization at each $\tau_e$ proves the guarantee; the exact lower-endpoint
subclass gives tightness.  Supplementary Section~\SuppRef{app:current-observation}
provides the full argument.

A certified envelope can represent a contractual value-loss rule or a
conservative bound.  An empirical forecast without a valid bound is a
different assumption: it does not inherit this guarantee.  Without any
certified retention, setting every lower factor to zero gives Uniform
Cutoff and $1/T$.  Noisy current values are covered when the cutoff
routine satisfies the stated $\beta$-approximate matching condition.

% END sections/algorithm

% BEGIN sections/competitive_analysis
\section{Competitive Analysis}
\label{sec:analysis}

Definitions~\ref{def:instance}--\ref{def:policy-adversary} make both the policy
space and the adversary's deterministic input class explicit.

\begin{theorem}[Tight adversarial competitive ratio]
\label{thm:main}
For every $T\geq1$, every finite nonempty $U$, and every fixed public
$\boldsymbol\delta\in[0,1]^{T-1}$,
\begin{equation}
 \sup_{\mathcal A\in\Pi(U,T,\boldsymbol\delta)}
 \inf_{\substack{I\in\mathfrak I_T^\infty(U,\boldsymbol\delta)\\
                 \OPT(I)>0}}
 \frac{\E_R[\mathcal A(I;R)]}{\OPT(I)}
 =\Gamma(\boldsymbol\delta).
 \label{eq:minimax-value}
\end{equation}
\DARC{} attains the lower bound without observing future batches.
Conversely, for every $\mathcal A\in\Pi(U,T,\boldsymbol\delta)$ and every
$\varepsilon>0$, there is a deterministic
$I_{\mathcal A,\varepsilon}\in
\mathfrak I_T^\infty(U,\boldsymbol\delta)$ with
$\OPT(I_{\mathcal A,\varepsilon})>0$, fixed before $R$, such that
\[
 \E_R[\mathcal A(I_{\mathcal A,\varepsilon};R)]
 \leq(\Gamma+\varepsilon)\OPT(I_{\mathcal A,\varepsilon}).
\]
All positive hard-instance edges may be supported on one $u^\star\in U$;
other supply vertices are isolated.
\end{theorem}

\begin{proof}[Proof sketch]
Let $p_k=\Pr(K=k)$ under \DARC{}.  An edge arriving at $s$ receives expected
retained coefficient
\begin{equation}
 L_s=\sum_{k=s}^{T}p_k\Delta_{s:k}=\Gamma.
 \label{eq:equalization}
\end{equation}
The identity follows backward from
$L_T=p_T=\Gamma$ and
$L_s=p_s+\delta_sL_{s+1}$.  At cutoff $k$, the arrived subset of a
peak-weight optimal union matching is feasible for DARC's MWM.  Applying
\eqref{eq:equalization} edgewise therefore gives
$\mathbb E_R[\DARC(I;R)]\geq\Gamma\OPT(I)$.

More explicitly, if $M^*$ is a peak-weight optimal union matching, the
witness at stage $k$ is
$M^*_{\leq k}=\{e\in M^*:a(e)\leq k\}$.
At the cutoff, all witness demand endpoints have arrived and remain
unmatched, and all supply endpoints remain unused.  It is therefore feasible even though DARC does
not know $M^*$ or its unrevealed edges.  The matching selected by DARC may
differ at every cutoff; only its weight must dominate this witness.  Summing
over the fixed benchmark edges gives
\[
 \E_R[\DARC(I;R)]
 \geq \sum_{e\in M^*}b_e
        \sum_{k=a(e)}^Tp_k\Delta_{a(e):k}
 =\Gamma\sum_{e\in M^*}b_e.
\]

For the converse, restrict all positive edges to one supply vertex and follow
a unit-edge empty spine.  If a policy claimed ratio $r>\Gamma$, a separately
fixed, sufficiently scaled hard suffix at each stage $j$ would force its
survival probability to satisfy $S_j\geq r/\Gamma_{j:T}$, where
$\Gamma_{j:T}=[1+\sum_{t=j}^{T-1}(1-\delta_t)]^{-1}$.  Each suffix is
selected from the conditional policy law before the private seed is sampled,
so the input remains deterministic and oblivious.  Abel summation on the
unbranched spine then yields
$r<1-r\sum_{t<T}(1-\delta_t)$, equivalently $r<\Gamma$, a contradiction.
Supplementary Section~\SuppRef{app:proofs} gives the full backward induction, conditional-seed coupling,
and finite-scale limiting argument.
\end{proof}

\paragraph{Why the hard suffix remains oblivious.}
The spine begins with a unit edge and has no subsequent arrivals.  Let
$S_j$ be the probability that its supply is still free before stage $j$.
Prefix indistinguishability makes this probability the same on any input
that agrees with the spine through stage $j-1$.  If $S_j>0$, fix a finite
scale $M$ and simulate the original policy using the conditional seed law.
The retained old edge is deterministic side information, while every new
suffix value is multiplied by $M$.  The simulated suffix policy counts
only new-edge reward divided by $M$; selecting the old edge ends it with
zero suffix payoff.  Induction selects a fixed suffix $J_{j,M,\eta}$ for
this policy, potentially depending on both $M$ and the error $\eta>0$.
The old-edge contribution is at most one, giving the ratio bound
$S_j(\Gamma_{j:T}+\eta)+1/M$.
If $S_j=0$, a sufficiently large sole new edge already contradicts a
positive claimed ratio.  Thus a claimed
ratio $r>\Gamma$ would require
$S_j\geq r/\Gamma_{j:T}$ after taking $M\to\infty$ and $\eta\downarrow0$.  Each finite-$M$
input is fixed in advance; conditioning is part of the proof, rather than
an instruction for the adversary to observe the sampled seed.  On the
unbranched spine, moving survival mass past a transition incurs the known
loss $1-\delta_t$.  Abel summation combines these survival requirements
into the contradiction in the proof sketch.  This also explains the role
of arbitrary finite scale separation in the upper bound.

The lower-bound calculation is pointwise.  Hence, for any exogenous input law
$\mathbf I\sim\mathsf P$ independent of $R$ and with finite positive expected
optimum,
\[
 \mathbb E_{\mathbf I,R}[\DARC(\mathbf I;R)]
 \geq\Gamma\,\mathbb E_{\mathbf I}[\OPT(\mathbf I)].
\]
No independence or stationarity across arrival stages is required.  Moreover,
for any input-independent cutoff law $q$, sole-edge inputs show that its exact
worst-case ratio is $\min_s L_s(q)$.  The budget identity
\eqref{eq:design-budget} bounds this value by $\Gamma$, and equality forces
all $L_s=\Gamma$; thus DARC is the unique optimal one-shot cutoff law.
\subsection{Same-model baselines}
\label{subsec:classical-comparison}

For a controlled comparison, every row of
Table~\ref{tab:classical-comparison} uses the same persistent demand, exact
revealed paths, irrevocable integral actions, and clairvoyant benchmark.
Arrival-Greedy, Arrival-RANKING, and Immediate-MWM commit only new demand;
Final-Greedy and Wait-Final postpone all matching to $T$ and use,
respectively, greedy edge selection or an exact MWM; Uniform Cutoff chooses
one stage uniformly and computes one active-set MWM.  Put
$D=\prod_{t<T}\delta_t$ and $m_U=\min\{2,|U|\}$.

\begin{table}[!ht]
\centering
\scriptsize
\setlength{\tabcolsep}{1.5pt}
\renewcommand{\arraystretch}{1.03}
\begin{tabular}{@{}
  >{\raggedright\arraybackslash}p{.29\columnwidth}
  >{\raggedright\arraybackslash}p{.23\columnwidth}
  >{\centering\arraybackslash}p{.20\columnwidth}
  >{\centering\arraybackslash}p{.16\columnwidth}@{}}
\toprule
Method & Use of known path & Exact CR here & $T=4$, $\delta=.75$ \\
\midrule
Arrival-Greedy
  & Current value only & $0$ & $.000$ \\
Arrival-RANKING
  & None & $0$ & $.000$ \\
Immediate-MWM
  & Current batch only & $0$ & $.000$ \\
Final-Greedy
  & Final values only & $D/m_U$ & $.211$ \\
Wait-Final MWM
  & Final values only & $D$ & $.422$ \\
Uniform Cutoff
  & Ignores $\boldsymbol\delta$ & $1/T$ & $.250$ \\
\textbf{DARC}
  & \textbf{Full loss schedule} & $\boldsymbol\Gamma$ & $\mathbf{.571}$ \\
Clairvoyant OPT
  & Future arrivals too & $1$ & $1.000$ \\
\bottomrule
\end{tabular}
\caption{Worst-case competitive ratios in one common model for $T\geq2$.
The last column uses homogeneous exact decay and $|U|\geq2$.
DARC's all-policy minimax claim uses the unrestricted finite-scale domain.}
\label{tab:classical-comparison}
\end{table}
\begin{corollary}[Exact same-model ratios]
\label{cor:baselines}
Every algorithmic ratio in Table~\ref{tab:classical-comparison} is exact.
Wait-Final is optimal among deterministic policies, whereas DARC is all-policy
randomized minimax on the unrestricted finite-scale class.
\end{corollary}
The supplement gives matching witnesses for every value.  These constants
should not be compared directly with immediate, fractional, or
static-window models, which change the action or feasibility boundary
\citep{KarpVaziraniVazirani1990,FengNiazadeh2022BatchingFull,
AshlagiEtAl2023Windowed}.  Here $\Gamma\geq1/T$ and $\Gamma\geq D$, with
homogeneous value $\Gamma=[T-(T-1)\delta]^{-1}$.

Table~\ref{tab:classical-comparison} distinguishes the cost of committing
capacity early from the cost of retaining value until the end.
An immediate policy can consume the only useful supply endpoint on the
common prefix, leaving no capacity for a much larger future edge.
Waiting preserves capacity but exposes old edges to the full product
decay $D$.  Uniform Cutoff shares capacity across possible arrival stages
without adapting its probabilities to the public losses.  DARC's
equalization balances these two costs.  The table compares guarantees
over the whole input class; it does not predict which policy wins on
each particular synthetic instance.

\subsection{Two-stage dynamic-range frontier}
\label{subsec:two-stage-frontier}

The shared-prefix obstruction also gives the exact value of a public range.

\begin{theorem}[Exact frontier under a positive value range]
\label{thm:two-stage-range}
Let $T=2$, $U=\{u\}$, and $\delta=\delta_1$.  If every positive base value
lies in $[m,B]$, where $0<m\leq B$, then the all-policy minimax ratio is one
for $\delta=1$ and otherwise
\begin{equation}
 c_\delta(m/B)=\frac{1-\delta m/B}{2-\delta-m/B}.
 \label{eq:dynamic-range-frontier}
\end{equation}
For $\delta<1$, an optimal policy accepts a largest stage-1 edge of value
$a$ with probability
$x(a)=(1-\delta)/(2-\delta-a/B)$, or waits and takes a best active stage-2
edge.
\end{theorem}
The policy equalizes the no-better-new-edge and conflicting-$B$ continuations.
Supplementary Section~\SuppRef{app:structural-results} proves achievability, the oblivious two-input upper bound, and
all boundary cases.

For $\delta<1$, suppose stage 1 has a positive largest value $a$,
and let $y$ be the largest new stage-2 value,
with $y=0$ when no positive edge arrives.  If $y\leq a$, waiting retains at
least $\delta a$, so the ratio is at least
$x(a)+(1-x(a))\delta$.  If $y\geq a$, the ratio is
$1-x(a)+x(a)a/y$, which is at least
$1-x(a)+x(a)a/B$.  The stated acceptance probability equalizes these two
expressions.  Their common value is $c_\delta(a/B)$, which is nondecreasing
in $a/B$; hence the positive floor provides the uniform guarantee
$c_\delta(m/B)$.  For the reverse bound, the two inputs sharing the
stage-1 value $m$ and having either no new edge or a conflicting value-$B$
edge impose the upper bounds $\delta+(1-\delta)p$ and $1-p+(m/B)p$
on any policy with first-stage commitment probability $p$.

\begin{corollary}[A cap alone does not improve the two-stage value]
\label{cor:two-stage-cap}
With only a public cap $b_e\in[0,B]$, $B>0$, and no positive floor, the exact
one-supply value is $1/(2-\delta)$.
\end{corollary}
The lower bound is DARC; the upper bound takes $m=B/H$ in
Theorem~\ref{thm:two-stage-range} and lets finite $H\to\infty$.
Thus every hard input remains finite.  A positive floor removes this limit and
the frontier rises continuously to one as $m/B\uparrow1$.

\paragraph{What changes when the range is finite?}
Write $H=B/m\geq1$ for a fixed positive dynamic range.  For $\delta<1$,
Theorem~\ref{thm:two-stage-range} gives
\begin{align}
 v_H&=\frac{H-\delta}{H(2-\delta)-1},\nonumber\\
 v_H-\frac1{2-\delta}
 &=\frac{(1-\delta)^2}
 {(2-\delta)[H(2-\delta)-1]}.
 \label{eq:finite-range-gap}
\end{align}
The improvement is strictly positive at every finite $H$, equals
$1-\Gamma$ at $H=1$, and vanishes at rate $O(1/H)$.
When $\delta=1$, the minimax value is one for every $H$.  DARC itself still has worst-case
ratio $\Gamma$: a sole stage-2 edge is captured with probability
$q_2=\Gamma$.  The improved value requires the range-aware policy, rather
than a stronger claim for DARC.

The original suffix proof uses a finite scaling parameter $M$ to suppress the
old edge, leaving a $1/M$ error before its limit; that parameter does not
bound the entire suffix's dynamic range.  Neither it nor $H=B/m$ is the
time horizon $T$, which is finite throughout.  A public cap $B$ alone
is different from a fixed positive range: Supplementary
Section~\SuppRef{app:cap-only} gives a bounded construction proving the
same minimax $\Gamma$ for every finite $T$ when values may approach zero.
No exact characterization is claimed for a fixed positive floor in the
general multi-stage matching model.
\subsection{Interval uncertainty collapses to its lower endpoint}
\label{subsec:interval-collapse}

The fixed-schedule theorem also gives a precise answer to the reviewer's
interval interpretation.  Fix $T$, finite nonempty $U$, and public vectors
$0\leq\underline\delta_t\leq\overline\delta_t\leq1$.  Let
$\mathfrak E_T^\infty(U,\underline{\boldsymbol\delta},
\overline{\boldsymbol\delta})$ contain deterministic trajectory instances in
which every input edge $e$ has a finite nonnegative path, revealed completely
with $B_{a(e)}$, and, whether or not $e$ is matched in a run, satisfies for
every $t=a(e),\ldots,T-1$
\begin{equation}
 \underline\delta_t w_e(t)
 \leq w_e(t+1)
 \leq \overline\delta_t w_e(t).
 \label{eq:interval-envelope}
\end{equation}
Let $\Pi_{\rm env}(U,T,\underline{\boldsymbol\delta},
\overline{\boldsymbol\delta})$ use the same uniform nonanticipation rule as
Definition~\ref{def:policy-adversary}, with the two bounds in the public
header.  This edge-wise pathwise class contains, and is broader than, the
model in which one global realized schedule is shared by every edge.

\begin{proposition}[Endpoint collapse]
\label{prop:interval-collapse}
Against an oblivious adversary on the unrestricted finite scale domain,
\[
 \sup_{\mathcal A\in\Pi_{\rm env}(U,T,\underline{\boldsymbol\delta},
                                  \overline{\boldsymbol\delta})}
 \inf_{\substack{I\in\mathfrak E_T^\infty(U,
       \underline{\boldsymbol\delta},\overline{\boldsymbol\delta})\\
       \OPT(I)>0}}
 \frac{\mathbb E_R[\mathcal A(I;R)]}{\OPT(I)}
 =\Gamma(\underline{\boldsymbol\delta}).
\]
Consequently, the upper endpoints do not affect the minimax value.
\end{proposition}

The lower bound runs DARC with $\underline{\boldsymbol\delta}$ and applies the
same edgewise coefficient argument to the pathwise lower envelope.  The exact
lower-endpoint trajectories form a subclass, so Theorem~\ref{thm:main} gives
the reverse inequality.  The supplement contains the full proof.
Thus no worst-case input must alternate high and low retention.  Zero lower
endpoints give the $1/T$ one-step-expiration boundary; if every lower endpoint
is positive, each positive-base old edge remains valuable.  Fixed public
decay is nontrivial because future competition, not decay, stays unknown.

% BEGIN sections/experiment_figure
\begin{figure*}[t]
  \centering
  \includegraphics[width=\textwidth]{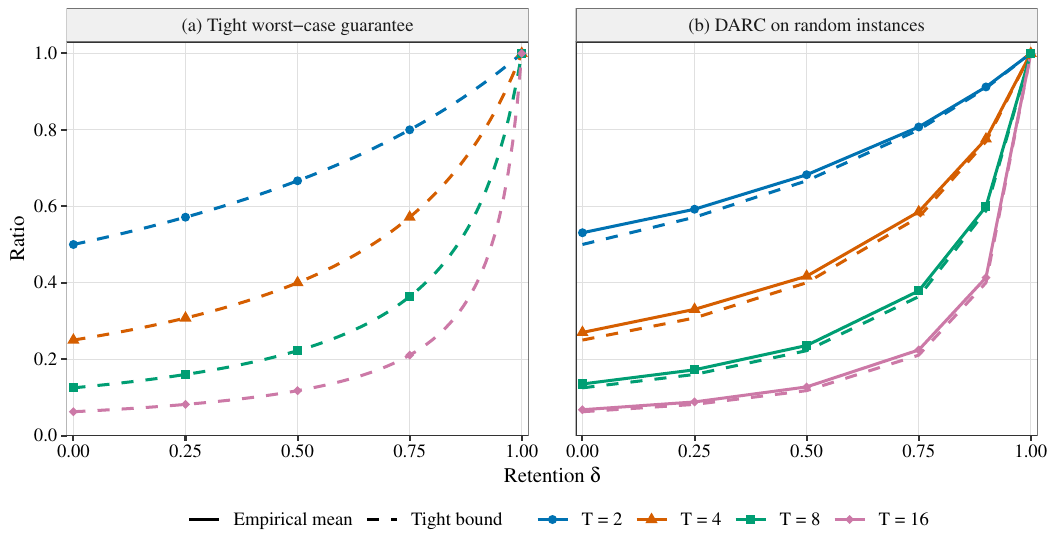}
  \caption{Theory and finite-instance behavior.  Panel (a) plots the tight
  homogeneous known-trajectory ratio.  Panel (b) overlays the exact mean
  DARC/OPT ratio on 12 uniform-weight, exact homogeneous-decay instances per
  point ($|U|=|V|=50$, density $0.15$); dashed curves are the analytical bound.}
  \Description{Two panels compare the analytical homogeneous-decay guarantee across horizons and retention factors, and mean DARC reward relative to OPT on the existing synthetic uniform-weight instances.}
  \label{fig:main-experiment}
\end{figure*}

% END sections/experiment_figure

\subsection{Exact gains from public arrival and compatibility support}
\label{subsec:public-structure}

Let $S=\{s_1<\cdots<s_m\}\subseteq[T]$ be a nonempty public set and
\[
 \mathfrak I_S^\infty(U,\boldsymbol\delta)
 :=\{I\in\mathfrak I_T^\infty(U,\boldsymbol\delta):
       V_t=\varnothing\text{ for }t\notin S\}.
\]
Put $\alpha_j=\Delta_{s_j:s_{j+1}}$ for $j<m$ and
\[
 \Gamma_S=
 \left[1+\sum_{j=1}^{m-1}(1-\alpha_j)\right]^{-1}.
\]

\begin{theorem}[Exact minimax value under public arrival support]
\label{thm:arrival-support}
The all-policy minimax value on
$\mathfrak I_S^\infty(U,\boldsymbol\delta)$ is $\Gamma_S$.
It is attained by drawing $J\in[m]$ with
\[
 \Pr(J=j)=\Gamma_S(1-\alpha_j)\ (j<m),
 \qquad \Pr(J=m)=\Gamma_S,
\]
and computing an active-graph MWM at stage $s_J$.
\end{theorem}
The cutoff law equalizes every supported-stage coefficient at $\Gamma_S$.
For the upper bound, publicly empty blocks can be simulated and all matches in
a block moved to its earlier supported stage without decreasing value; the
resulting $m$-stage problem has schedule
$(\alpha_1,\ldots,\alpha_{m-1})$.  The supplement proves this compression and
the induced policy coupling formally.
The compression uses certified absence of new information.  Between
$s_j$ and $s_{j+1}$, every available edge was already revealed at $s_j$,
and its value can only decrease.  For a fixed private seed, an original
policy's actions through that empty block can therefore be simulated when
the block begins.  Moving those disjoint commitments to $s_j$ preserves
feasibility and weakly increases their reward.  The effective retention
between successive informative stages is the product $\alpha_j$, which
is why the support-aware formula charges one combined loss for the block.
Since $1-\prod_t\delta_t\leq\sum_t(1-\delta_t)$,
$\Gamma_S\geq\Gamma$: full support recovers $\Gamma$, a singleton gives one,
and $S=\{1,T\}$ gives $1/(2-\Delta_{1:T})$.

Now suppose a public compatibility support has components with disjoint endpoints
$C_1,\ldots,C_r$, no edge crosses components, and the admissible class factors
as $\mathfrak I^\oplus=\mathfrak I_1\oplus\cdots\oplus\mathfrak I_r$.
Each local class contains its empty input and a positive-OPT input.  Let $v_c$
be its local all-policy minimax value.

\begin{theorem}[Compatibility-component decomposition]
\label{thm:component-decomposition}
Under these product-class assumptions,
$\operatorname{Val}(\mathfrak I^\oplus)=\min_{c\in[r]}v_c$.
\end{theorem}
Componentwise policies give the lower bound by additivity; for the reverse,
the adversary leaves every component except a worst one empty.  The supplement
formalizes the product-class and private-randomness argument.
If every local class obeys public stages $S_c$ and contains the corresponding
one-active-supply temporal-star hard family with arbitrary finite scale
separation, then $v_c=\Gamma_{S_c}$ and component-specific cutoffs attain the
global value $\min_c\Gamma_{S_c}$.  The embedding and product assumptions are
essential: sparsity alone does not help, because the hard temporal star is
already a tree.
\begin{corollary}[Conflict-free public support]
\label{cor:conflict-free-support}
If public compatibility information certifies that no supply vertex is
incident to positive-value demand arriving in two different stages, then an
MWM of every new batch, executed immediately, is offline optimal; the minimax
value is one.
\end{corollary}
Here the positive-weight union graph separates by arrival stage.  Immediate
batch MWMs therefore form one peak-weight global matching.  A complete proof is given in the supplement's side-information section.
These results separate useful structure from a mere neighbor catalog.
A public temporal star still contains the one-supply hard family and can retain
value $\Gamma$; certified empty epochs yield $\Gamma_S$; certified absence of
cross-stage supply conflict yields one.

% END sections/competitive_analysis

% BEGIN sections/experiments
\section{Experiments}
\label{sec:experiments}

Enumeration and a Hungarian solver audited the theory on 2,064 sparse
$50\times50$ instances and 3,055 tiny inputs.  At $\delta=.75$, DARC's mean
reward/OPT for $T=2,4,8,16$ was $.807,.585,.379,.224$, above the guarantees
$.800,.571,.364,.211$; no identity failed.  Hard-pair, Abel, residual-policy,
protocol, and reproducibility details are in the supplement and archive.

\begin{table}[!ht]
\centering
\begin{tabular}{rcc}
\toprule
$T$ & Guarantee $\Gamma$ & Mean DARC/OPT\\
\midrule
2  & .800 & .807\\
4  & .571 & .585\\
8  & .364 & .379\\
16 & .211 & .224\\
\bottomrule
\end{tabular}
\caption{The existing $\delta=.75$ homogeneous, uniform-weight
cross-section, displayed alongside the analytical guarantee.}
\label{tab:main-darc-means}
\end{table}

Table~\ref{tab:main-darc-means} makes the reported cross-section explicit.
$\Gamma$ is a pointwise bound, while the mean describes generated graphs.
Independent batches need not reproduce the upper proof's shared-prefix
conflict, and the adversarial infimum need not occur on a fixed value grid.
Performance above $\Gamma$ therefore illustrates finite-instance behavior
without contradicting tightness.

\paragraph{Protocol and independent checks.}
The deterministic Hungarian solver pads rectangular graphs with
zero-weight dummy vertices.  An independent enumerator checks small
matching matrices; a separate dynamic program checks feasible matchings
and execution times, auditing the peak-value characterization independently.
Demand is balanced across stages and permuted.  Edges are sampled at the
selected density, adding an edge for otherwise isolated demand.  The design
includes uniform and clipped lognormal weights, homogeneous and
nonstationary exact schedules, and revealed edge-specific trajectories
no worse than the public schedule.

Cutoff randomness is integrated exactly, so variation comes from generated
instances.  Cell seeds derive from master seed 20260712 and design labels,
with 12 replications per main cell.  Figure~\ref{fig:main-experiment}
displays the homogeneous, uniform-weight slice.

\paragraph{Finite-scale tightness diagnostic.}
The existing two-stage diagnostic has one supply vertex and a stage-1 edge
of value one.  The two fixed continuations share that entire first-stage
history: either no new edge arrives, or a conflicting edge of value $H>1$
arrives at stage two.  Equalizing their branch ratios gives
\[
 \rho_H=\frac{H-\delta}{H(2-\delta)-1},\qquad
 x_H=\frac{H(1-\delta)}{H(2-\delta)-1},
\]
where $x_H$ is the first-stage commitment probability.  At $\delta=.75$,
the existing tests with $H=10,100,10^4$ give
$.804348,.800403,.800004$, respectively, converging to $\Gamma=.8$.
This diagnostic isolates the scale separation in the impossibility proof;
it does not assert an optimal ratio for every bounded multi-stage class.

One-edge diagnostics verify coefficient equalization, and the multi-stage
spine checks the Abel certificate.  These computations audit the analytical
identities; they do not replace the minimax proof.  The residual extension
retains DARC's cutoff matching and matches remaining capacity later,
providing descriptive gains without a stronger claimed competitive ratio.
Complete protocols, additional plots, and reproduction instructions appear
in Supplementary Section~\SuppRef{app:experiments}.

% END sections/experiments

% BEGIN sections/conclusion
\section{Conclusion}

DARC needs no arrival forecast yet attains the exact randomized minimax ratio
$\Gamma$ under public exact decay and fixed oblivious inputs.  Platform
information has a precise value: public empty stages yield $\Gamma_S$,
endpoint-disjoint product components decompose, and a positive value floor
improves the exact two-stage one-resource frontier.  A cap alone does not,
retention envelopes collapse to their lower endpoint, and exogenous stochastic
arrivals preserve the pointwise guarantee after averaging.  Fixed positive-range
multi-stage domains, uncertified future retention, abandonment, and reusable supply
remain distinct problems.

\paragraph{AI-use disclosure.}
OpenAI Codex assisted with literature triage, drafting, editing, code, and
proof checks.  The bounded-cap and current-observation extensions were also
drafted and checked with Codex; the revision prompts and tool information
are recorded in Section~\SuppRef{app:ai-revision}.  The authors retain
responsibility for verification and the submitted claims.

% END sections/conclusion

\clearpage
% References are embedded here; no BibTeX run is required.

  \clearpage
  \StartSupplement
  \section*{Supplementary Material}
  
% BEGIN supplement_body

% BEGIN sections/supplementary_proofs
\section{Full Proofs}
\label{app:proofs}

Fix a finite horizon $T$, a finite nonempty supply set $U$, and the public
schedule $\boldsymbol\delta$.  We use the main paper's instance, history, and
policy definitions.  Put $\ell_t=1-\delta_t$ and
\[
 \Gamma_{k:T}=\left(1+\sum_{t=k}^{T-1}\ell_t\right)^{-1},
 \qquad \Gamma=\Gamma_{1:T}.
\]
The class $\mathfrak I_T^\infty(U,\boldsymbol\delta)$ contains only finite
batches and finite values but has no common value cap.  It contains the
one-active-supply hard subclass and is closed under multiplying any hard
suffix by an arbitrary finite positive factor and appending it to a valid
prefix.

\paragraph{Proof map for Theorem~\MainRef{thm:main}.}
Coefficient equalization and the DARC guarantee below establish the lower
bound of the main competitive-ratio theorem.  Normalized suffix hardness and
the subsequent tight-ratio theorem establish its all-policy upper bound while
keeping every hard continuation deterministic and independent of the realized
seed.  The intervening cutoff theorem proves the stronger uniqueness claim
within the one-snapshot policy class.
\begin{lemma}[Prefix indistinguishability]
\label{lem:prefix-indistinguishability}
Write $I\equiv_t I'$ if $B_s(I)=B_s(I')$ for every $s\leq t$.  For every
$\mathcal A\in\Pi(U,T,\boldsymbol\delta)$ and fixed seed $r$, if
$I\equiv_t I'$, then the induced histories, actions, and resource states
$(h_s,M_s,F_s,Q_s)$ agree for every $s\leq t$.
\end{lemma}
\begin{proof}
Induct on $s$.  Equal first batches give equal histories.  At each later
stage, the common history and seed give the same action by the main paper's uniform policy definition; therefore the next free-supply and pending-demand sets agree, and equal next
batches complete the induction.
\end{proof}

\subsection{Peak-value characterization}

\begin{lemma}
When each revealed edge discloses its complete path, let
$P_e=\max_{k\geq a(e)}w_e(k)$.  Then
$\OPT(I)=\MWM(G^\cup,P)$.
\end{lemma}
\begin{proof}
The edges selected by any feasible schedule form one matching, and each earns
at most its peak.  Conversely, take a peak-weight maximum matching.  Its edges
are vertex-disjoint, so each may be executed independently at a peak stage
without interfering with any other selected edge; there is no per-stage
throughput constraint.
\end{proof}

\subsection{Trajectory-profile cutoff}

For an edge $e$ arriving at $s$, define
\[
 \widehat w_e(k)=\max_{\tau\geq k}w_e(\tau),
 \qquad r_e(k)=\widehat w_e(k)/P_e.
\]
Edges with $P_e=0$ are discarded.
Let $\mathcal C$ be a finite catalog, public before stage 1, of possible
normalized profiles including their arrival stages.  Assume each profile may
appear alone in a one-supply, one-edge instance.  Here an input-independent
one-snapshot policy draws its cutoff before stage 1, makes no earlier match,
freezes at the cutoff a matching of edges revealed by then, and thereafter
only executes that matching.  Define
\[
 \rho_{\mathcal C}
 =\max_{q\geq0:\sum_kq_k=1}
   \min_{(s,r)\in\mathcal C}\sum_{k=s}^{T}q_kr(k).
\]

\begin{theorem}[Trajectory-profile cutoff]
Sample $K$ from an optimizing $q$.  At $K$, compute an MWM of revealed edges
using suffix-peak weights $\widehat w_e(K)$, freeze its endpoints, and execute
each selected edge at a suffix peak.  This policy is
$\rho_{\mathcal C}$-competitive, and the ratio is exact among
input-independent one-snapshot policies.
\end{theorem}
\begin{proof}
Let $M^*$ be a peak-weight optimal union matching.  Conditional on $K=k$, the
edges of $M^*$ already revealed are a feasible witness of total suffix-peak
weight
$\sum_{e\in M^*:a(e)\leq k}\widehat w_e(k)$.  Averaging over $K$ assigns each
$e$ at least
$P_e\sum_{k\geq a(e)}q_kr_e(k)\geq\rho_{\mathcal C}P_e$.
Summing proves the lower bound.  For the reverse within this policy class, use
one supply vertex and a sole edge of any catalog profile; its ratio is exactly
the corresponding coefficient.  The adversary chooses a minimizing profile.
\end{proof}

\subsection{DARC's guarantee and cutoff optimality}

For exact known decay, set
$\Delta_{s:k}=\prod_{t=s}^{k-1}\delta_t$, with
$\Delta_{s:s}=1$.  Let $p_t=\Pr_R(K=t)$ under \DARC{}.

\begin{lemma}[Coefficient equalization]
For every $s\in[T]$,
\[
  \sum_{k=s}^{T}p_k\Delta_{s:k}=\Gamma.
\]
\end{lemma}
\begin{proof}
The expression is $p_T=\Gamma$ when $s=T$.  If it equals $\Gamma$ at
$s+1$, then at $s$ it equals
$p_s+\delta_s\Gamma=\Gamma(1-\delta_s)+\delta_s\Gamma=\Gamma$.
\end{proof}

\begin{theorem}
For every finite exact-known-decay instance,
\[
 \E_R[\DARC{}(I;R)]\geq\Gamma\OPT(I).
\]
\end{theorem}
\begin{proof}
Let $M^*$ be an optimal union matching and let $s_e$ be the arrival stage of
$e\in M^*$.  Conditional on $K=k$,
$M^*_{\leq k}=\{e\in M^*:s_e\leq k\}$ is feasible in the active graph, and
$w_e(k)=\Delta_{s_e:k}w_e(s_e)$.  Hence
\[
 \DARC{}(I)\mid(K=k)
 \geq\sum_{e\in M^*:s_e\leq k}
       \Delta_{s_e:k}w_e(s_e).
\]
Expectation and coefficient equalization give
\[
\begin{aligned}
 \E_R[\DARC{}(I;R)]
 &\geq\sum_{e\in M^*}w_e(s_e)
          \sum_{k=s_e}^{T}p_k\Delta_{s_e:k}\\
 &=\Gamma\OPT(I).
\end{aligned}
\]
\end{proof}

For any input-independent cutoff $q$, write
$L_s(q)=\sum_{k=s}^{T}q_k\Delta_{s:k}$.

\begin{theorem}[Exact cutoff ratio]
The exact ratio of $q$ is $\min_sL_s(q)$.  DARC is the unique cutoff law
maximizing this minimum, with value $\Gamma$.
\end{theorem}
\begin{proof}
The preceding matching witness gives the lower bound, while a sole unit edge
arriving at $s$ gives ratio exactly $L_s(q)$.  Since
\[
\begin{aligned}
 L_s&=q_s+\delta_sL_{s+1},\qquad L_T=q_T,\\
 1&=L_1+\sum_{s=2}^{T}(1-\delta_{s-1})L_s,
\end{aligned}
\]
$\min_sL_s\leq\Gamma$.  Equality and
$q_s=L_s-\delta_sL_{s+1}\geq0$ force every $L_s=\Gamma$, including when
$\delta_s=1$, and therefore
$q_s=\Gamma(1-\delta_s)$ for $s<T$ and $q_T=\Gamma$.
\end{proof}

\subsection{Full proof of interval-envelope endpoint collapse}

Fix public vectors
$0\leq\underline\delta_t\leq\overline\delta_t\leq1$.  Every deterministic
input edge $e$ has a complete finite nonnegative path, revealed on arrival,
and for every $t=a(e),\ldots,T-1$ obeys
\[
 \underline\delta_t w_e(t)
 \leq w_e(t+1)
 \leq\overline\delta_t w_e(t),
\]
regardless of whether $e$ remains unmatched in a particular run.  This is the
edge-wise interval class defined in the main paper.

\begin{proposition}[Endpoint collapse]
\label{prop:app-interval-collapse}
For the unrestricted interval class with arbitrary finite scales, the all-policy minimax value
is $\Gamma(\underline{\boldsymbol\delta})$ and is independent of
$\overline{\boldsymbol\delta}$.
\end{proposition}
\begin{proof}
Run DARC using the lower vector.  For an edge arriving at $s$ and a cutoff
$k\geq s$, repeated application of the lower inequality gives
\[
 w_e(k)\geq w_e(s)\underline\Delta_{s:k},\qquad
 \underline\Delta_{s:k}:=\prod_{r=s}^{k-1}\underline\delta_r .
\]
Because every upper factor is at most one, arrival is a peak.  Conditional on
$K=k$, the arrived subset of a peak-weight optimal union matching is feasible.
Averaging and coefficient equalization for
$\underline{\boldsymbol\delta}$ give
\[
\begin{aligned}
 \mathbb E_R[\DARC(I;R)]
 &\geq\sum_{e\in M^*}w_e(s_e)
       \sum_{k=s_e}^T p_k\underline\Delta_{s_e:k}\\
 &=\Gamma(\underline{\boldsymbol\delta})\OPT(I).
\end{aligned}
\]
For the reverse inequality, the interval class contains every exact-lower
trajectory $w_e(t+1)=\underline\delta_t w_e(t)$.  The fixed-schedule
all-policy impossibility theorem applies to that subclass on the unrestricted
finite-scale domain.  Thus the robust value is exactly
$\Gamma(\underline{\boldsymbol\delta})$.
\end{proof}
\begin{corollary}[Exact same-model baseline ratios]
For $T\geq2$, Arrival-Greedy, Arrival-RANKING, and Immediate-MWM have ratio
zero.  Final-Greedy, Wait-Final MWM, Uniform Cutoff, and DARC have exact ratios
\[
  \frac{1}{\min\{2,|U|\}}\prod_{t<T}\delta_t,\qquad
  \prod_{t<T}\delta_t,\qquad \frac1T,\qquad \Gamma.
\]
\end{corollary}
\begin{proof}
A stage-1 value-$\varepsilon$ edge followed by a conflicting stage-2 unit edge
defeats each immediate rule; one supply makes RANKING's random order
irrelevant.  At $T$, edge-weight greedy is a $1/2$-approximation to final MWM,
and final MWM is at least
$D=\prod_{t<T}\delta_t$ times the peak-weight optimum.  For tightness, place
at stage 1 supply $u_1,u_2$, demand $v_1,v_2$, and edges
$w(u_1,v_1)=1+\eta$ and $w(u_1,v_2)=w(u_2,v_1)=1$.  Global edge-sorted
greedy takes only the first edge and earns $D(1+\eta)$ at $T$, whereas OPT
takes the other two at arrival and earns $2$; letting $\eta\downarrow0$ gives
$D/2$ (also when $D=0$).  This witness requires $|U|\geq2$.  When
$|U|=1$, edge-weight greedy is the exact final MWM, so the Wait-Final
argument and its sole-stage-1 witness give ratio $D$.  The same sole stage-1
edge makes Wait-Final tight.
Uniform Cutoff has every $L_s\geq1/T$ and $L_T=1/T$.  DARC has every
$L_s=\Gamma$.  A sole final-stage edge is tight for both cutoff policies.
\end{proof}

Thus DARC weakly dominates Uniform Cutoff and Wait-Final.  Relative to the
trajectory-oblivious uniform law, its gain is
\[
 \frac{\Gamma}{1/T}
 =\frac{T}{1+\sum_{t<T}(1-\delta_t)}.
\]

\subsection{Randomized impossibility}

We prove the matching upper bound by a strengthened backward induction.  It
is important that the statement permits an arbitrary random initial state;
later policies are obtained by conditioning an earlier policy on survival.

Fix $u^\star\in U$.  For $k\in[T]$, let $\mathcal N_k$ be the subclass on
stages $k,\ldots,T$ in which every positive edge is incident to $u^\star$, one
unit edge arrives at $k$, every revealed edge subsequently decays at equality,
arbitrary incident demand may arrive later, and all other supply vertices are
isolated.  In particular, $\OPT(J)\geq1$ for $J\in\mathcal N_k$.

\begin{definition}[State-augmented suffix policy]
Such a policy starts stage $k$ with $u^\star$ free and zero accrued payoff.  It
is specified by a law $\nu$ for an auxiliary state $Z$ and a nonanticipating
decision rule; $Z$ may encode a complete private seed and deterministic side
information.  After $(\nu,\pi)$ is fixed, the adversary selects a deterministic
suffix without observing a realization of $Z$; only afterward is $Z\sim\nu$
sampled independently of that suffix.  Payoff counts only suffix-instance
edges.
\end{definition}

\begin{lemma}[Normalized suffix hardness]
\label{lem:suffix-hardness}
For every state-augmented randomized nonanticipating policy $\mathcal A$ and
every $\varepsilon>0$, there is a fixed deterministic
$J\in\mathcal N_k$ such that
\[
 \E[\mathcal A(J)]
 \leq(\Gamma_{k:T}+\varepsilon)\OPT(J).
\]
\end{lemma}

\begin{proof}
We use backward strong induction on $k$.  At $k=T$, the instance containing
only the unit edge suffices because the resource is free and the carried
payoff is zero.  Fix $k<T$ and assume the claim for every strict suffix.  Let
$r=\Gamma_{k:T}+\varepsilon$.  If $r>1$, the unit-edge instance already
suffices.  Otherwise, suppose for contradiction that $\mathcal A$ has ratio
strictly larger than $r$ on every instance in $\mathcal N_k$.

Run $\mathcal A$ on the empty spine: the unit edge arrives at $k$, no other
demand arrives, and its stage-$t$ value is
\[
 D_t=\prod_{u=k}^{t-1}\delta_u,
 \qquad D_k=1.
\]
Let $\mathsf{Free}_j:=\{u^\star\in F_j\}$ and
$S_j:=\Pr_R(\mathsf{Free}_j)$; in particular, $S_k=1$.
Lemma~\ref{lem:prefix-indistinguishability} makes $S_j$ identical on all
inputs sharing the empty prefix through stage $j-1$.
Fix $j>k$, a scale $M>0$, and an error $\eta>0$.  If $S_j=0$, append a
single value-$M$ edge at $j$.  Online reward is at most 1 and offline reward
at least $M$, contradicting the assumed positive ratio for large finite $M$.
Hence $S_j>0$.

Define a suffix policy $\mathcal B_{j,M}$ as follows.  It draws
$R'\sim\mathcal L(R\mid\mathsf{Free}_j)$.  On the fixed empty prefix, the
history and internal state of $\mathcal A$ are functions of $R'$, so no extra
state sample is needed.  The policy feeds $\mathcal A$ the deterministic
old-incumbent path and new suffix-edge values multiplied by $M$, and records
only new-edge reward divided by $M$.  If $\mathcal A$ selects the old
incumbent, $\mathcal B_{j,M}$ stops with zero payoff.  The conditional seed
law and old-edge path are fixed before any deterministic suffix is selected;
therefore $\mathcal B_{j,M}$ is a state-augmented nonanticipating policy on
$\mathcal N_j$.
For every deterministic $J\in\mathcal N_j$, let $I_{j,M}(J)$ be the empty
prefix followed by $MJ$, and let $Y_{j,M}(J)$ be the reward that $\mathcal A$
earns from edges belonging to $MJ$.  Coupling the two executions with the same
conditional complete seed gives
\begin{equation}
 \E[Y_{j,M}(J)\mid \mathsf{Free}_j]
 =M\E[\mathcal B_{j,M}(J)].
 \label{eq:app-simulation}
\end{equation}

By induction, a fixed $J_{j,M,\eta}\in\mathcal N_j$ satisfies
\[
 \E[\mathcal B_{j,M}(J_{j,M,\eta})]
 \leq(\Gamma_{j:T}+\eta)\OPT(J_{j,M,\eta}).
\]
Let $X^{\rm old}_{j,M,\eta}$ be all reward earned from the original
incumbent on $I_{j,M}(J_{j,M,\eta})$.  Pointwise,
$0\leq X^{\rm old}_{j,M,\eta}\leq1$, and suffix-edge reward is zero on
$\mathsf{Free}_j^c$.  Equation~\eqref{eq:app-simulation} therefore gives
\begin{align}
 \E[\mathcal A(I_{j,M}(J_{j,M,\eta}))]
 &=\E[X^{\rm old}_{j,M,\eta}]
   +\E[Y_{j,M}(J_{j,M,\eta})]\\
 &\leq1+S_jM(\Gamma_{j:T}+\eta)
              \OPT(J_{j,M,\eta}).
 \label{eq:app-reward-decomp}
\end{align}
Moreover, OPT may ignore the incumbent and execute the scaled suffix optimum:
\begin{equation}
 \OPT(I_{j,M}(J_{j,M,\eta}))
 \geq M\OPT(J_{j,M,\eta}).
 \label{eq:app-opt-decomp}
\end{equation}
Dividing \eqref{eq:app-reward-decomp} by \eqref{eq:app-opt-decomp} and using
$\OPT(J_{j,M,\eta})\geq1$ yields
\begin{equation}
 \frac{\E[\mathcal A(I_{j,M}(J_{j,M,\eta}))]}
      {\OPT(I_{j,M}(J_{j,M,\eta}))}
 \leq S_j(\Gamma_{j:T}+\eta)+\frac1M.
 \label{eq:app-scaled-suffix}
\end{equation}
The contradictory assumption, followed by $M\to\infty$ and
$\eta\downarrow0$, forces
\begin{equation}
  S_j\geq r/\Gamma_{j:T}
  \qquad(j=k+1,\ldots,T).
  \label{eq:app-survival}
\end{equation}
The hard suffix may change with both $M$ and $\eta$.  This causes no limiting
issue because \eqref{eq:app-scaled-suffix} holds for each separately fixed
deterministic input; no random or common limiting suffix is used.

Let $\tau$ be the stage at which the policy takes the incumbent on the empty
spine, with $\tau=\infty$ if it never does, and set
$S_{T+1}=\Pr_Z(\tau=\infty)$.  Because
$\Pr_Z(\tau=t)=S_t-S_{t+1}$, Abel summation yields
\begin{align}
 \E[\mathcal A(\text{spine})]
 &=\sum_{t=k}^{T}D_t(S_t-S_{t+1})\\
 &=1-\sum_{t=k}^{T-1}(D_t-D_{t+1})S_{t+1}
      -D_TS_{T+1}\\
 &\leq1-\sum_{t=k}^{T-1}D_t\ell_tS_{t+1}.
 \label{eq:app-abel}
\end{align}
The spine has offline value 1.  Combining the assumption, 
\eqref{eq:app-survival}, and \eqref{eq:app-abel} gives
\begin{equation}
 r<1-r\sum_{t=k}^{T-1}
          \frac{D_t\ell_t}{\Gamma_{t+1:T}}.
 \label{eq:app-before-identity}
\end{equation}
It remains to evaluate the sum.  Since
$1/\Gamma_{t+1:T}=1+\sum_{u=t+1}^{T-1}\ell_u$ and
$D_t\ell_t=D_t-D_{t+1}$,
\begin{align*}
 \sum_{t=k}^{T-1}\frac{D_t\ell_t}{\Gamma_{t+1:T}}
 &=\sum_{t=k}^{T-1}D_t\ell_t
   +\sum_{u=k+1}^{T-1}\ell_u\sum_{t=k}^{u-1}D_t\ell_t\\
 &=\sum_{t=k}^{T-1}D_t\ell_t
   +\sum_{u=k+1}^{T-1}\ell_u(1-D_u)\\
 &=\sum_{t=k}^{T-1}\ell_t.
\end{align*}
Thus \eqref{eq:app-before-identity} implies
$r<1-r\sum_{t=k}^{T-1}\ell_t$, or $r<\Gamma_{k:T}$, contradicting the
definition of $r$.  The induction is complete.
\end{proof}

\begin{theorem}[Tight randomized ratio]
On $\mathfrak I_T^\infty(U,\boldsymbol\delta)$, no randomized online policy has
competitive ratio greater than $\Gamma$.
\end{theorem}
\begin{proof}
Apply Lemma~\ref{lem:suffix-hardness} with $k=1$ and let
$\varepsilon\downarrow0$.  Every suffix in the construction is chosen from
the relevant conditional policy distribution before the realized seed is
known.  Hence each violating input is fixed and the adversary is oblivious.
For each $j,M,\eta$, the proof uses a separate deterministic input rather than
an adaptively traversed tree.  The scaling parameter is finite on every such
input; the limiting argument
only chooses a sufficiently large finite scale for any claimed ratio above
$\Gamma$.
\end{proof}

\paragraph{Scale qualification.}
The preceding proof makes a bounded prefix negligible relative to a hard
suffix.  At a fixed finite scale $M$, equation~\eqref{eq:app-scaled-suffix}
retains a $1/M$ error.  This scale does not specify the whole input's dynamic
range.  A public cap without a positive floor still has exact value
$\Gamma$, by the separate bounded construction in
Section~\ref{app:cap-only}.  A fixed positive floor changes the class;
Section~\ref{app:finite-range-interpretation} gives the exact two-stage
rank-one frontier.  Normalizing a completed hard input afterward would not
justify either statement for an arbitrary scale-sensitive policy, since it
may change that policy's actions.

\subsection{Deterministic ratio}

\begin{theorem}
On $\mathfrak I_T^\infty(U,\boldsymbol\delta)$, the optimal deterministic
competitive ratio is $\prod_{t=1}^{T-1}\delta_t$.
\end{theorem}
\begin{proof}
Wait-Final leaves all endpoints free.  Every edge that OPT uses at stage $s$
is worth at least
\[
 w_e(s)\prod_{t=s}^{T-1}\delta_t
 \geq w_e(s)\prod_{t=1}^{T-1}\delta_t
\]
at $T$, and all these edges remain a simultaneous matching.  This proves the
lower bound.

For the upper bound, use one supply vertex and a unit edge at stage 1.  Follow
the exact-decay empty spine.  If a deterministic policy first commits at a stage
$j<T$, fix a continuation with an incident edge of value $M$ at $j+1$; its
ratio tends to zero as $M\to\infty$.  If it never commits before $T$, the
unbranched spine leaves value exactly $\prod_{t<T}\delta_t$, whereas OPT
takes the edge at value 1.  Because the policy is deterministic, the chosen
continuation is fixed in advance.  The Wait-Final lower guarantee does not
require an unrestricted range; only this matching upper construction uses
scale separation.
\end{proof}

\subsection{Further consequences}

\begin{proposition}[Nondecreasing boundary]
If every edge remains feasible through $T$ and
$w_e(t+1)\geq w_e(t)$, then Wait-Final is optimal.
\end{proposition}
\begin{proof}
The union of edges selected by OPT is a global matching.  Wait-Final leaves
all its endpoints free, and each such edge is worth at least its OPT
match-time value at $T$.  The final maximum-weight matching is therefore at
least OPT and, by definition, cannot exceed it.
\end{proof}

\begin{proposition}[Approximate matching oracle]
If the cutoff subroutine returns, deterministically or in conditional
expectation, a $\beta$-approximation to the current maximum-weight matching,
then its expected reward is at least $\beta\Gamma\OPT$.
\end{proposition}
\begin{proof}
At each cutoff, multiply the witness inequality in the
DARC proof by $\beta$, then apply coefficient equalization.
\end{proof}

For an equal grid of width $\Delta=h/(T-1)$ and exponential retention
$\delta=e^{-\lambda\Delta}$,
\[
 \Gamma_\Delta
 =\frac{1}{1+(T-1)(1-e^{-\lambda\Delta})}
 \longrightarrow\frac{1}{1+\lambda h}.
\]
More generally, if
$\delta_j=\exp(-\int_{t_j}^{t_{j+1}}\lambda(s)\,ds)$ on partitions whose
mesh vanishes, then $\Gamma$ converges to
$[1+\int_0^h\lambda(s)\,ds]^{-1}$.  A continuous cutoff with density
$\Gamma\lambda(t)$ before $h$ and an atom $\Gamma$ at $h$ equalizes the
retained coefficient of every benchmark edge.  This proves a continuous-time
lower analogue under regularity; it is not an impossibility theorem for
models allowing decisions at every real time.

\subsection{Two-stage advice frontier}

Let $T=2$, let the common exact known retention factor be $\delta$, and set
$c_\delta=1/(2-\delta)$.  Advice is a feasible stage-1 matching
$\widehat M_1$.  \emph{Follow-Advice} commits it and makes an optimal
stage-2 completion.  Write $\operatorname{ADV}(I,\widehat M_1)$ for its value;
advice is correct when this value is OPT.  For an advice-using policy $\mathcal A$, define
\begin{align*}
 \operatorname{Rob}(\mathcal A)
 &=\inf_{I,\widehat M_1}
   \frac{\E_R[\mathcal A(I,\widehat M_1;R)]}{\OPT(I)},\\
 \operatorname{Con}(\mathcal A)
 &=\inf_{(I,\widehat M_1):\operatorname{ADV}=\OPT}
   \frac{\E_R[\mathcal A(I,\widehat M_1;R)]}{\OPT(I)}.
\end{align*}

\begin{theorem}
On $\mathfrak I_2^\infty(U,\delta)$, the tight frontier is
\[
  \sup_{\mathcal A:\operatorname{Rob}(\mathcal A)\geq r}
       \operatorname{Con}(\mathcal A)
  =1-(1-\delta)r,
  \qquad 0\leq r\leq c_\delta.
\]
\end{theorem}
\begin{proof}
For achievability, set $q=r/c_\delta$.  With probability $q$, ignore advice
and run two-stage DARC; otherwise run Follow-Advice.  Arbitrary advice gives
at least $q c_\delta\OPT=r\OPT$.  Correct advice gives at least
$(1-q+q c_\delta)\OPT=[1-(1-\delta)r]\OPT$.

For the upper bound, use one supply vertex.  A unit edge arrives at stage 1,
retains value $\delta$, and the message recommends taking it.  Let $x$ be the
algorithm's probability of doing so.  If no new edge arrives, the advice is
correct and
$\operatorname{Con}(\mathcal A)\leq x+(1-x)\delta$.  If instead a value-$H$
incident edge arrives at stage 2 under the same message, then
$\operatorname{Rob}(\mathcal A)\leq(1-x)+x/H$; letting $H\to\infty$ and using
$\operatorname{Rob}(\mathcal A)\geq r$ gives $r\leq1-x$.
Combining the inequalities yields
$\operatorname{Con}(\mathcal A)\leq
\delta+(1-\delta)(1-r)=1-(1-\delta)r$.
The two inputs share the complete first-stage history and advice.
\end{proof}

% END sections/supplementary_proofs

% BEGIN sections/supplementary_structural_results
\section{Structural Side Information and Bounded Dynamic Range}
\label{app:structural-results}

This section gives three exact refinements of the main minimax theorem.  The
first exploits public knowledge of stages at which demand may arrive.  The
second shows how a public compatibility decomposition separates the minimax
problem.  The third identifies the exact effect of a positive value range in
the rank-one, two-stage class.  All adversaries below remain oblivious in the
sense defined in the main paper.

\subsection{Exact value under public arrival support}

Fix a nonempty public set
\[
 S=\{s_1<\cdots<s_m\}\subseteq[T]
\]
and let
\[
 \mathfrak I_S^\infty(U,\boldsymbol\delta)
 :=\{I\in\mathfrak I_T^\infty(U,\boldsymbol\delta):
          V_t=\varnothing\text{ for every }t\notin S\}.
\]
For consecutive supported stages, put
\begin{align*}
 \alpha_j&:=\Delta_{s_j:s_{j+1}}
 =\prod_{t=s_j}^{s_{j+1}-1}\delta_t
 &&(j<m),\\
 \Gamma_S&:=
 \left(1+\sum_{j=1}^{m-1}(1-\alpha_j)\right)^{-1}.
\end{align*}
Empty sums have value zero, so $\Gamma_S=1$ when $m=1$.

\begin{lemma}[Compression of publicly empty stages]
\label{lem:blank-stage-compression}
For every randomized online policy $\mathcal A$ on
$\mathfrak I_S^\infty(U,\boldsymbol\delta)$, there is a randomized
nonanticipating policy $\mathcal A^\sharp$ that acts only at stages in $S$
and satisfies, for every
$I\in\mathfrak I_S^\infty(U,\boldsymbol\delta)$ and every $R$,
\[
 \mathcal A^\sharp(I;R)\geq \mathcal A(I;R).
\]
Immediately before each supported stage, the two coupled executions have the
same free-supply and pending-demand sets.
\end{lemma}
\begin{proof}
Couple the policies with the same master seed.  Immediately after observing
$B_{s_j}$, policy $\mathcal A^\sharp$ internally simulates $\mathcal A$
through stages $s_j,\ldots,s_{j+1}-1$, feeding it the publicly known empty
batches after $s_j$; for $j=m$, simulate through $T$.  No unknown observation
is used in this simulation.  The union of all edges that $\mathcal A$ would
select in the simulated block is a matching on the endpoints free and
pending at $s_j$.  Policy $\mathcal A^\sharp$ executes that entire matching
at $s_j$ and retains the simulated internal state for the next block.

The common exact schedule scales every edge in the block
by the same nonincreasing factors.  Moving each simulated match to $s_j$
therefore weakly increases its value.  Unlimited within-stage throughput
makes the union feasible.  At the end of the block the same endpoints have
departed in both executions, proving the state assertion.  Induction over
$j$ proves the pathwise reward inequality.  The construction is
nonanticipating because every simulated intervening batch is fixed publicly
to be empty.
\end{proof}

Consider the following support-aware version of DARC.  It samples an index
$J\in[m]$ according to
\begin{equation}
 q_j:=\Pr(J=j)=
 \begin{cases}
  \Gamma_S(1-\alpha_j),&j<m,\\
  \Gamma_S,&j=m,
 \end{cases}
 \label{eq:support-aware-law}
\end{equation}
waits until $s_J$, and computes an exact MWM of all demand revealed by then.

\begin{theorem}[Exact minimax value under public arrival support]
\label{thm:support-aware-minimax}
For every finite nonempty $U$ and every nonempty public $S\subseteq[T]$,
\[
 \sup_{\mathcal A}
 \inf_{\substack{I\in\mathfrak I_S^\infty(U,\boldsymbol\delta)\\
                  \OPT(I)>0}}
 \frac{\E_R[\mathcal A(I;R)]}{\OPT(I)}
 =\Gamma_S.
\]
The support-aware policy in \eqref{eq:support-aware-law} attains the lower
bound.  The supremum ranges over policies that know
$(U,T,\boldsymbol\delta,S)$ before execution.
\end{theorem}
\begin{proof}
For an edge arriving at $s_j$, define its expected retained coefficient
\[
 L_j:=\sum_{\ell=j}^{m}q_\ell\Delta_{s_j:s_\ell}.
\]
Then $L_m=q_m=\Gamma_S$, and backward induction using
$L_j=q_j+\alpha_jL_{j+1}$ gives $L_j=\Gamma_S$ for every $j$.  Let $M^*$ be
a peak-weight optimal union matching.  Conditional on $J=\ell$, the edges of
$M^*$ that arrived by $s_\ell$ form a feasible witness for the cutoff MWM.
The same edgewise calculation as in the main DARC proof therefore yields
\[
 \E_R[\mathcal A_S(I;R)]
 \geq\sum_{e\in M^*}b_e L_{j(e)}
 =\Gamma_S\OPT(I),
\]
where $a(e)=s_{j(e)}$.

For the reverse inequality, contract the original horizon to the $m$
supported epochs.  Its public retention schedule is
$(\alpha_1,\ldots,\alpha_{m-1})$, and expanding a compressed instance inserts
only empty batches.  Peak values and OPT are unchanged.  By
Lemma~\ref{lem:blank-stage-compression}, every original-horizon policy is
pathwise dominated by a policy acting only at the supported epochs, which is
a valid policy for this compressed problem.  Apply the main all-policy
impossibility theorem to the compressed schedule.  For every
$\varepsilon>0$ it supplies a fixed finite compressed instance on which the
dominating policy has ratio at most $\Gamma_S+\varepsilon$.  Expanding that
instance gives the same upper bound for the original policy.  Letting
$\varepsilon\downarrow0$ proves the claim.
\end{proof}

\begin{remark}
Since $1-\prod_{t=a}^{b}\delta_t\leq
\sum_{t=a}^{b}(1-\delta_t)$, public arrival support gives
$\Gamma_S\geq\Gamma(\boldsymbol\delta)$.  The inequality can be strict when
positive-loss stages are known to contain no arrivals.  The two endpoints
are recovered: $S=[T]$ gives the original DARC value, while a singleton $S$
gives value one.
\end{remark}

\subsection{Decomposition over public compatibility components}

Let a public compatibility support have finitely many vertex-disjoint
components $C_1,\ldots,C_r$, with no realized edge crossing components.  For
each $c$, let $\mathfrak J_c$ be a local instance class on $C_c$ containing
its empty instance $0_c$ and at least one input with positive OPT.  Assume
that the global class is the Cartesian product
\begin{equation}
 \mathfrak J_1\oplus\cdots\oplus\mathfrak J_r
 :=\{I_1\cup\cdots\cup I_r:I_c\in\mathfrak J_c\}.
 \label{eq:component-product-class}
\end{equation}
Thus the adversary may choose every component separately and may leave any
proper subset of components empty.  Define
\[
 v_c:=\sup_{\mathcal A_c}
 \inf_{\substack{I_c\in\mathfrak J_c\\\OPT(I_c)>0}}
 \frac{\E[\mathcal A_c(I_c)]}{\OPT(I_c)},
\]
where $\mathcal A_c$ knows all public data associated with $C_c$.

\begin{theorem}[Component decomposition]
\label{app:component-decomposition}
The product class in \eqref{eq:component-product-class} has global minimax value
\[
 \operatorname{Val}
   (\mathfrak J_1\oplus\cdots\oplus\mathfrak J_r)
 =\min_{c\in[r]}v_c.
\]
\end{theorem}
\begin{proof}
Fix $\varepsilon>0$.  In component $c$, run a policy whose ratio is at least
$v_c-\varepsilon$.  The component actions have disjoint endpoints and their
union is feasible.  Moreover, both online reward and the union-graph optimum
are additive across components.  Hence, for every global input,
\begin{align*}
 \E[\mathcal A(I)]
 &=\sum_c\E[\mathcal A_c(I_c)]\\
 &\geq\sum_c(v_c-\varepsilon)\OPT(I_c)\\
 &\geq(\min_cv_c-\varepsilon)\OPT(I).
\end{align*}
Letting $\varepsilon\downarrow0$ proves the lower bound; attainment of the
component suprema is not required.

For the upper bound, fix $c^*\in\arg\min_cv_c$ and restrict the adversary to
inputs with $I_c=0_c$ for every $c\neq c^*$.  On this slice, any global policy
induces a valid randomized policy for $C_{c^*}$: the empty histories of the
other components are deterministic side information and any cross-component
randomness is part of its private state.  Its worst-case ratio is therefore
at most $v_{c^*}$.  Taking the supremum over global policies proves the reverse
inequality.
\end{proof}

\begin{corollary}[Componentwise support-aware cutoffs]
\label{cor:componentwise-support-aware}
Suppose component $c$ admits arrivals only at a public nonempty set
$S_c=\{s_{c,1}<\cdots<s_{c,m_c}\}$.  Assume its local class contains an
embedding of every one-active-supply compressed hard instance on these
epochs, with arbitrary finite scale separation, while all of its admissible
inputs obey that arrival support.  Put
\[
 \Gamma_{S_c}:=
 \left[
 1+\sum_{j=1}^{m_c-1}
 \left(1-\Delta_{s_{c,j}:s_{c,j+1}}\right)
 \right]^{-1}.
\]
Then $v_c=\Gamma_{S_c}$ and the global value is
$\min_c\Gamma_{S_c}$.  It is attained by running independent
support-aware cutoffs componentwise.
\end{corollary}
\begin{proof}
The edgewise proof of Theorem~\ref{thm:support-aware-minimax} gives the local
lower bound on every graph respecting $S_c$.  The assumed temporal-star
embedding supplies its compressed all-policy upper bound.  Apply
Theorem~\ref{app:component-decomposition}.
\end{proof}

\subsection{Exact two-stage value with a positive dynamic range}

The next result is deliberately rank-one.  With several interacting supply
vertices, a per-edge dynamic range alone does not determine the minimax value;
the public compatibility structure can create additional matching conflicts.
Fix one active supply vertex $u^\star$, let every positive edge be incident to
$u^\star$, and isolate all other supply vertices.  Let
$\mathfrak R_2[m,B]$ be this two-stage class with
\[
 0<m\leq b_e\leq B<\infty
\]
for every positive edge; a batch may be empty.  Put
$\lambda:=m/B\in(0,1]$ and
\begin{equation}
 c_\delta(\lambda):=
 \begin{cases}
 \displaystyle\frac{1-\delta\lambda}{2-\delta-\lambda},
    &(\delta,\lambda)\neq(1,1),\\[6pt]
 1,&(\delta,\lambda)=(1,1).
 \end{cases}
 \label{eq:bounded-rank-one-value}
\end{equation}

\begin{theorem}[Exact rank-one value with bounded positive values]
\label{thm:bounded-rank-one}
For $T=2$ and public retention $\delta\in[0,1]$,
\[
 \sup_{\mathcal A}
 \inf_{\substack{I\in\mathfrak R_2[m,B]\\\OPT(I)>0}}
 \frac{\E_R[\mathcal A(I;R)]}{\OPT(I)}
 =c_\delta(\lambda).
\]
\end{theorem}
\begin{proof}
Only the largest positive base value in each batch matters.  If a positive
stage-1 edge exists, let its largest value be $x$ and put $z=x/B$.  Match a
largest such edge at stage 1 with probability
\begin{equation}
 p(x):=
 \begin{cases}
 \displaystyle\frac{1-\delta}{2-\delta-x/B},
       &(\delta,x/B)\neq(1,1),\\[6pt]
 0,&(\delta,x/B)=(1,1).
 \end{cases}
 \label{eq:bounded-rank-one-policy}
\end{equation}
If the edge is not taken, wait until stage 2 and select the largest current
value among the retained and newly arriving edges.  If stage 1 is empty,
simply wait.

Let $y$ be the largest new stage-2 base value, with $y=0$ when that batch is
empty.  The offline value is $\max\{x,y\}$.  When $y\leq x$, the policy's
ratio is at least
\[
 p(x)+(1-p(x))\delta.
\]
When $y\geq x$, its ratio is
\[
 1-p(x)+p(x)x/y
 \geq 1-p(x)+p(x)x/B.
\]
The choice in \eqref{eq:bounded-rank-one-policy} equalizes these two lower
bounds at
\[
 c_\delta(z)=\frac{1-\delta z}{2-\delta-z}.
\]
For $(\delta,z)\neq(1,1)$, differentiation gives
\[
 \frac{d}{dz}c_\delta(z)
 =\frac{(1-\delta)^2}{(2-\delta-z)^2}\geq0.
\]
Thus $z\geq\lambda$ implies $c_\delta(z)\geq
c_\delta(\lambda)$.  The exceptional point has value one and is attained by
waiting.  This proves achievability.

For the upper bound, use two inputs with the same sole stage-1 edge of value
$m$.  The first has no stage-2 edge; the second has a conflicting stage-2
edge of value $B$.  If an arbitrary policy takes the first edge with
probability $p$, its two ratios are at most
\[
 \delta+(1-\delta)p,
 \qquad
 1-p+\lambda p,
\]
respectively.  Their minimum is maximized by equalizing them, which gives
exactly \eqref{eq:bounded-rank-one-value}.  The adversary selects one of the
two deterministic continuations from $p$, before the realized seed is
sampled, so it remains oblivious.
\end{proof}

\begin{corollary}[A cap without a positive floor]
\label{cor:rank-one-cap-only}
Let $\mathfrak R_2[0,B]$ allow arbitrary positive base values in $(0,B]$ and
zero-value edges, but impose no positive lower bound.  Its exact randomized
minimax value is
\[
 \frac{1}{2-\delta}.
\]
\end{corollary}
\begin{proof}
The ordinary two-stage DARC guarantee gives the lower bound.  For every
$H>1$, the capped class contains the two-input construction in the preceding
proof with $m=B/H$.  Its upper value is
$c_\delta(1/H)$, which converges to $1/(2-\delta)$ as
$H\to\infty$.
\end{proof}

\subsection{Finite dynamic range versus a finite cap}
\label{app:finite-range-interpretation}

For the preceding two-stage rank-one class, put $H=B/m\in[1,\infty)$.
When $\delta<1$, its exact minimax value and excess over DARC's
unrestricted guarantee are
\begin{align}
 v_H&=\frac{H-\delta}{H(2-\delta)-1},\nonumber\\
 v_H-\frac1{2-\delta}
 &=\frac{(1-\delta)^2}
 {(2-\delta)[H(2-\delta)-1]}.
 \label{eq:app-finite-range-gap}
\end{align}
This follows by substituting $m/B=1/H$ and subtracting
$1/(2-\delta)$.  The difference is positive for finite $H$ and
$\delta<1$, and is $O(1/H)$ for fixed $\delta$.
At $H=1$ the value is one.  At $\delta=1$ it is one for every $H$,
including the separately defined boundary point $(\delta,H)=(1,1)$.

This improvement belongs to the range-aware policy of
Theorem~\ref{thm:bounded-rank-one}.  DARC still has exact ratio
$1/(2-\delta)$ in this class: a sole stage-2 edge of any allowed positive
value is caught only at the terminal cutoff.  Its probability is
$q_2=1/(2-\delta)$, and the pointwise guarantee proves the reverse bound.
The existing finite-family numbers at $\delta=.75$,
$H=10,100,10^4$, namely $.804348,.800403,.800004$, consequently also
illustrate the exact finite-range frontier.  No new experiment is needed
for this algebraic interpretation.

The scale $M$ in the unrestricted suffix proof suppresses an old
incumbent and leaves a $1/M$ branch error.  It is not a uniform bound
on the dynamic range inside the chosen suffix, which may itself contain
separated scales.  Fixing $H=B/m$ for a general multi-stage class
therefore changes the domain; the unrestricted proof alone cannot
establish its exact minimax value.  The next result addresses a public
cap without a positive floor, a different restriction.

\subsection{A cap alone for every finite horizon}
\label{app:cap-only}

For $B>0$, write
\[
 \mathfrak I_T^B(U,\boldsymbol\delta)
 :=\{I\in\mathfrak I_T^\infty(U,\boldsymbol\delta):
           b_e\leq B\ \forall e\}.
\]
The cap is public before the policy is chosen.  Positive base values
may be arbitrarily small; there is no positive floor.

\begin{proposition}[Cap-only minimax value]
\label{prop:cap-only-minimax}
For every finite $T$, finite nonempty $U$, fixed public exact schedule,
and public $B>0$,
\[
 \sup_{\mathcal A}\inf_{\substack{I\in\mathfrak I_T^B\!\left(U,\boldsymbol\delta\right)\\
                                      \OPT(I)>0}}
 \frac{\E_R[\mathcal A(I;R)]}{\OPT(I)}
 =\Gamma(\boldsymbol\delta).
\]
\end{proposition}
\begin{proof}
DARC supplies the lower bound pointwise.  For the reverse, it suffices
to use one active supply vertex and isolate the others.  Change the
public unit of value to $B$, so that the cap is one.  This is a fixed
bijection of domains and policy maps before execution, not a rescaling
chosen after seeing a hard instance or assuming a scale-invariant policy.

For a suffix $k{:}T$, let $F_k(\lambda)$ be the all-policy minimax value
on all finite rank-one exact-decay inputs whose positive base values
belong to $[\lambda,1]$, with $0<\lambda\leq1$ and positive OPT.
The floor is public, batches may be empty, and the class does not require
a unit initial edge.  Policies may use arbitrary private randomness
and internal state.  Put
\[
 \ell_t=1-\delta_t,\qquad
 \Gamma_{k:T}=[1+\sum_{t=k}^{T-1}\ell_t]^{-1}.
\]
DARC gives $F_k(\lambda)\geq\Gamma_{k:T}$.  We show by backward
induction that
\begin{equation}
 \lim_{\lambda\downarrow0}F_k(\lambda)=\Gamma_{k:T}.
 \label{eq:cap-floor-limit}
\end{equation}
For $k=T$, observing the sole batch and taking a best edge gives
$F_T(\lambda)=1$.

Fix $k<T$, a policy $\mathcal A$ for the floor class, and its
worst-case ratio $r$.  Start a spine with a sole stage-$k$ incumbent
of base value $\lambda$ and no subsequent arrival.  Write
$D_t=\Delta_{k:t}$ and let $S_j$ be the probability that supply is free
before $j$.  Set
\[
 \mu=\sqrt\lambda,\qquad
 \epsilon=\lambda/\mu=\sqrt\lambda.
\]
Before selecting any suffix, fix an injective tagging of suffix demand
identities into a namespace disjoint from the incumbent.  For $j>k$ with
$S_j>0$, simulate $\mathcal A$ using its complete seed
conditional on survival to $j$.  The old edge and its history are fixed
side information.  The simulation feeds every suffix identity through
the fixed tagging and counts only new suffix-edge reward;
if the old edge is taken, it thereafter outputs empty actions on the
true suffix.  This is a valid randomized nonanticipating policy on
the suffix class $[\mu,1]$.  Its conditional seed law can be encoded
by a uniform master seed, exactly as in the main model.

For any $\eta>0$, the definition of $F_j(\mu)$ supplies a deterministic
suffix $J$ of positive OPT whose new-edge ratio is at most
$F_j(\mu)+\eta$.  Append the same tagged $J$ directly to the common
empty prefix.  Its identity map was fixed before the policy was tested,
so no transformation changes an identity-sensitive policy's actions.
Every new positive
base value is in $[\mu,1]\subseteq[\lambda,1]$; no edge is scaled.
Its optimum is at least $\mu$, the old edge contributes at most
$\lambda$, and new-edge reward is zero if supply was already consumed.
Prefix coupling therefore implies
\begin{equation}
 r\leq\epsilon+S_j\bigl(F_j(\mu)+\eta\bigr).
 \label{eq:cap-survival-error}
\end{equation}
The suffix may depend on $\mathcal A,\lambda,j,\eta$, but is fixed
before the realized seed.  If $S_j=0$, a sole new edge of base value
$\mu$ instead gives $r\leq\epsilon$.

Suppose $r>\epsilon$.  Then every $S_j>0$ and
$S_j\geq(r-\epsilon)/(F_j(\mu)+\eta)$.
On the unbranched spine, divide reward and OPT by $\lambda$.
The same Abel summation as in the unrestricted proof yields
\begin{align}
 r&\leq1-\sum_{t=k}^{T-1}D_t\ell_t S_{t+1}\nonumber\\
  &\leq1-(r-\epsilon)C_{k,\eta}(\lambda),
 \label{eq:cap-abel}
\end{align}
where
\[
 C_{k,\eta}(\lambda)
 :=\sum_{t=k}^{T-1}
       \frac{D_t\ell_t}{F_{t+1}(\sqrt\lambda)+\eta}.
\]
Consequently,
\begin{equation}
 r\leq\frac{1+\epsilon C_{k,\eta}(\lambda)}
              {1+C_{k,\eta}(\lambda)}.
 \label{eq:cap-uniform-bound}
\end{equation}
This also holds when $r\leq\epsilon$, since $\epsilon\leq1$.
The bound is uniform over policies and hence bounds $F_k(\lambda)$.
First take $\eta\downarrow0$; denominators stay positive because
$F_{t+1}(\mu)\geq\Gamma_{t+1:T}>0$.
Then the induction hypothesis and the existing telescoping identity give
\[
 C_{k,0}(\lambda)\longrightarrow
 \sum_{t=k}^{T-1}\frac{D_t\ell_t}{\Gamma_{t+1:T}}
 =\sum_{t=k}^{T-1}\ell_t.
\]
Together with $\epsilon\to0$, the uniform bound proves
\eqref{eq:cap-floor-limit}.

Finally, a cap-only policy restricts to a valid policy on every
$[\lambda,1]$ class.  A floor-informed policy is allowed to ignore its
extra information, so the cap-only worst-case value is at most
$F_1(\lambda)$ for every $\lambda>0$.  Taking the limit gives
$\Gamma$.  This constructs only bounded deterministic inputs, while
allowing positive values to approach zero across the hard family.
\end{proof}

This argument does not characterize $F_k(\lambda)$ at a fixed
$\lambda>0$ when $k<T-1$, nor the fixed-floor general matching problem.
The two-stage rank-one frontier above is the exact fixed-range result.

% END sections/supplementary_structural_results

% BEGIN sections/supplementary_information
\section{Optional Public Information and Stochastic Arrivals}
\label{app:information-variants}

This section separates three information regimes that are easily conflated:
the distribution-free adversarial model of the main theorem, a restriction
defined by public compatibility information, and an exogenous stochastic
prior.  None changes how a realized matching is defined.

\subsection{Demand identities, matching, and revelation}

Each $V_t$ is a finite set of newly arriving demand \emph{identities}; the
sets are pairwise disjoint and may be empty.  An identity $v\in V_t$ arrives
once at $a(v)=t$.  If it is not matched then, it remains pending and is not
inserted into a later batch.  Repeated customer or query types are represented
by distinct identities, for example $v=(t,i)$, carrying a common type label.

A matching is a set of edges with no repeated supply or demand endpoint.
At stage $t$, the action $M_t$ uses only the free supply $F_t$ and pending
demand $Q_t$.  Consequently, $\bigcup_{s\leq t}M_s$ is a matching for every
$t$.  Both endpoints of an accepted edge leave permanently.  Empty matchings
are feasible.

The arrival record $B_t=(V_t,E_t,b|_{E_t})$ reveals the complete realized
neighborhood
\[
 N_I(v)=\{u\in U:(u,v)\in E(I)\}
\]
of every $v\in V_t$, as well as every incident base value.  No edge incident
to this identity is added later.  Since $\boldsymbol\delta$ is public,
observing $b_e$ reveals $w_e(k)=b_e\Delta_{a(e):k}$ for all remaining stages.
The main theorem requires this exact on-arrival observation, but it requires
no information about future batches.

\subsection{Current observation without future-path revelation}
\label{app:current-observation}

Keep persistent demand, one-use supply, integral irrevocable actions,
unlimited within-stage throughput, and a deterministic input fixed before
the private seed.  Fix a public lower-retention vector
$\underline{\boldsymbol\delta}\in[0,1]^{T-1}$.  Every edge has a finite
nonnegative path, predetermined for all $t\geq a(e)$, satisfying
\[
 w_e(t+1)\geq\underline\delta_t w_e(t).
\]
Its realized neighborhood is revealed on arrival.  At each stage the
policy observes true current weights of all pending edges, but not their
future weights.  No upper envelope or monotonicity is required.  The
offline benchmark remains the best clairvoyant feasible matching schedule.

\begin{proposition}[Current-observation value]
\label{prop:app-current-observation}
DARC calibrated to $\underline{\boldsymbol\delta}$ satisfies
\[
 \E_R[\DARC(I;R)]
 \geq\Gamma(\underline{\boldsymbol\delta})\OPT(I).
\]
On the class with arbitrary finite scales, this is also the all-policy
minimax value.
\end{proposition}
\begin{proof}
Fix an optimal offline schedule, let $M^*$ be its selected edges, and
write $\tau_e$ for its execution stage of $e$.  Conditional on $K=k$,
consider the matching
\[
 M^*_{\leq k}:=\{e\in M^*:\tau_e\leq k\}.
\]
All its edges have arrived by $k$, and their endpoints remain available
because DARC has not committed earlier.  Iterating the lower envelope
gives, for $k\geq\tau_e$,
\[
 w_e(k)\geq w_e(\tau_e)
       \prod_{t=\tau_e}^{k-1}\underline\delta_t.
\]
The current-weight MWM dominates this feasible witness.  Hence, with
$p_k$ the cutoff probabilities,
\[
\begin{aligned}
 \E_R[\DARC(I;R)]
 &\geq\sum_{e\in M^*}w_e(\tau_e)
       \sum_{k=\tau_e}^T p_k
          \prod_{t=\tau_e}^{k-1}\underline\delta_t\\
 &=\Gamma(\underline{\boldsymbol\delta})
       \sum_{e\in M^*}w_e(\tau_e)\\
 &=\Gamma(\underline{\boldsymbol\delta})\OPT(I).
\end{aligned}
\]
Equalization is indexed by the offline execution time, rather than by an
arrival peak.  Thus the proof does not need future-path revelation or
nonincreasing weights.  For the upper bound, restrict to exact
lower-endpoint paths.  There, every current observation is determined
by the public schedule and revealed base values; a current-observation
policy can be simulated in the main model.  The main all-policy upper
bound therefore applies even though that model supplies more information.
\end{proof}

\paragraph{What must be certified, and what may be estimated.}
The known quantity is a common lower bound on each realized transition,
not a prediction of future identities or base values.  With no useful
lower bound, choosing $\underline\delta_t=0$ gives Uniform Cutoff and
the exact unrestricted guarantee $1/T$.  A forecast substituted for a
certified bound can fail: with two stages, forecasting retention one
forces a terminal cutoff, whereas a sole stage-1 edge whose true terminal
value is zero gives zero reward.  Thus an estimated latency-value curve
does not automatically carry the exact-decay theorem's certificate.

Current-weight errors are a separate issue.  If each cutoff subroutine
returns conditional expected true weight at least $\beta$ times the
true current MWM, the witness proof gives
$\beta\Gamma(\underline{\boldsymbol\delta})$.  For example, suppose every
current estimate satisfies
$w_e/\kappa\leq\widetilde w_e\leq\kappa w_e$, uniformly over pending
edges and cutoffs, with $\kappa\geq1$.  An exact MWM $\widetilde M$ for
these estimates then satisfies
\[
 w(\widetilde M)\geq\kappa^{-1}\widetilde w(\widetilde M)
 \geq\kappa^{-1}\widetilde w(M^{\rm cur})
 \geq\kappa^{-2}w(M^{\rm cur}),
\]
where $M^{\rm cur}$ is a true current-weight MWM.  This gives
$\Gamma(\underline{\boldsymbol\delta})/\kappa^2$ under the stated
uniform distortion condition.  It does not certify an erroneous
retention forecast.  Paths reacting to realized actions or the private
seed also remain outside this oblivious-input analysis.

\subsection{Public compatibility support}

\begin{definition}[Type-level compatibility support]
\label{def:compatibility-support}
A public support is a finite type set $\Theta$ and a bipartite graph
\[
 \overline G=(U,\Theta,\overline E).
\]
Every arriving identity reveals a type $\theta(v)\in\Theta$, and its realized
neighborhood obeys
\[
 N_I(v)\subseteq
 \overline N(\theta(v))
 :=\{u\in U:(u,\theta(v))\in\overline E\}.
\]
In the exact-support variant equality is required.  The public support may
also specify admissible arrival stages for each type.  The adversary still
fixes all realized identities, types, edges, and base values before $R$ and
reveals them stagewise.
\end{definition}

This model captures eligibility known from platform rules: a restaurant zone
can be served only by certain courier pools, or a query type can be routed
only to compatible model endpoints.  It does not announce the future realized
identities or their edge values.

Let $\mathfrak I(\mathcal S)$ be any subclass of
$\mathfrak I_T^\infty(U,\boldsymbol\delta)$ containing a positive-OPT input
and selected by public side
information $\mathcal S$, such as Definition~\ref{def:compatibility-support},
arrival windows, or a value cap.

\begin{proposition}[Pointwise safety under public restrictions]
\label{prop:side-information-lower}
For every such restriction,
\[
 \inf_{\substack{I\in\mathfrak I(\mathcal S)\\\OPT(I)>0}}
 \frac{\mathbb E_R[\DARC(I;R)]}{\OPT(I)}
 \geq \Gamma(\boldsymbol\delta).
\]
No compatibility support is needed to compute DARC's cutoff law.
\end{proposition}
\begin{proof}
The main theorem proves the inequality separately for every deterministic
exact-decay instance.  Restricting its universal quantifier preserves it.
The cutoff probabilities depend only on $(T,\boldsymbol\delta)$; at the
cutoff, the MWM routine uses the realized graph revealed by then.
\end{proof}

Additional topology can improve the best possible ratio, so the lower bound
must not automatically be called tight on every restricted class.  Define
\[
 \operatorname{Val}(\mathcal S)
 :=\sup_{\mathcal A}
   \inf_{\substack{I\in\mathfrak I(\mathcal S)\\\OPT(I)>0}}
   \frac{\mathbb E_R[\mathcal A(I;R)]}{\OPT(I)}.
\]
Always $\Gamma(\boldsymbol\delta)\leq\operatorname{Val}(\mathcal S)\leq1$.
The two boundaries are both meaningful.

\begin{proposition}[When the hard topology survives]
\label{prop:hard-topology-survives}
If $\mathfrak I(\mathcal S)$ contains the one-active-supply hard family
$\mathcal N_1$ used in the randomized impossibility proof, including its
arbitrary finite scale separation, then
\[
 \operatorname{Val}(\mathcal S)=\Gamma(\boldsymbol\delta).
\]
\end{proposition}
\begin{proof}
Proposition~\ref{prop:side-information-lower} gives the lower bound.  The
impossibility proof uses only $\mathcal N_1$, so it embeds unchanged in the
restricted class and gives the reverse inequality.
\end{proof}

Thus merely publishing a potential temporal star does not resolve the hard
choice: even if the platform knows that all future requests can conflict at
one resource, the unseen future scale can still distinguish the shared-prefix
continuations.

\begin{proposition}[Conflict-free public topology]
\label{prop:conflict-free-topology}
Suppose the public restriction certifies that, in every admissible instance,
no supply vertex is incident to positive-value demand arriving in two
different stages.  Then computing an MWM of each arriving batch immediately
is offline optimal, and $\operatorname{Val}(\mathcal S)=1$.
\end{proposition}
\begin{proof}
Demand identities already belong to one stage.  Under the hypothesis, the
positive-weight union graph decomposes by arrival stage with disjoint supply
sets.  Its peak-weight MWM is therefore the union of independent batch MWMs.
Exact decay is nonincreasing, so every edge has its peak at arrival.  Executing
these batch MWMs immediately realizes the union-graph optimum.
\end{proof}

If the complete future realized graph \emph{and} all its base values are
announced before stage 1, the algorithm can likewise implement the
clairvoyant schedule and attain ratio one.  This is strictly more information
than a compatibility skeleton.

\subsection{Value ranges, distributions, and partial observation}

In the main adversarial class, each $b_e$ is a finite nonnegative number,
hidden before $a(e)$ and exactly observed at that arrival.  The class has no
common cap because the all-policy upper proof uses arbitrary finite scale
separation.  That closure is not used either to calculate the cutoff
probabilities or to prove DARC's lower guarantee.

If a public cap $b_e\in[0,B]$ is imposed without a positive floor,
Proposition~\ref{prop:cap-only-minimax} proves that the all-policy minimax
value remains $\Gamma$ for every finite horizon.  Its bounded construction
uses arbitrarily small positive base values instead of unbounded values.
If there is also a fixed positive lower bound, the optimal ratio may
depend on the dynamic range and topology; the exact two-stage rank-one
frontier is established in Section~\ref{app:finite-range-interpretation}.

A known distribution of $b_e$ can be exploited by a Bayesian policy, provided
the realized value is still revealed on arrival.  By contrast, if only a
range, distribution, or noisy signal is observed even after arrival, the
cutoff MWM cannot in general be computed from true current weights.  That is a
partial-observation or bandit-feedback model, not the model of the main
theorem.  One transferable statement is the approximate-oracle result: if the
matching returned at every cutoff has conditional expected true weight at
least a $\beta$ fraction of the true active-graph MWM, then the same witness
proof gives a $\beta\Gamma$ guarantee.

\subsection{An exogenous stochastic-arrival overlay}

\begin{definition}[Exogenous stochastic instance]
\label{def:stochastic-overlay}
Let $\mathsf P$ be a probability law on finite instances in
$\mathfrak I_T^\infty(U,\boldsymbol\delta)$.  A complete instance
$\mathbf I\sim\mathsf P$ is sampled before execution and independently of the
algorithm's private seed $R$.  At stage $t$, only
$\mathbf B_t=(\mathbf V_t,\mathbf E_t,\mathbf b|_{\mathbf E_t})$ is revealed.
Almost surely the batches are finite and pairwise disjoint.  The law may have
arbitrary dependence across stages; independence, stationarity, and
identically distributed arrivals are not assumed.
\end{definition}

Repeated types are compatible with disjoint batches: one may label the
$i$th realized identity at stage $t$ by $(t,i)$ and separately record its
type $\theta(t,i)$.  A nonanticipating stochastic-model action is measurable
with respect to the current information
\[
 \mathcal F_t
 =\sigma(R,\mathbf B_1,M_1,\ldots,
              \mathbf B_{t-1},M_{t-1},\mathbf B_t)
\]
and lies in the same feasible set $\mathcal M(h_t)$.

When
$0<\mathbb E_{\mathbf I\sim\mathsf P}[\OPT(\mathbf I)]<\infty$, define the
ratio-of-expectations Bayesian measure
\[
 \operatorname{BR}_{\mathsf P}(\mathcal A)
 :=\frac{\mathbb E_{\mathbf I\sim\mathsf P,R}
                    [\mathcal A(\mathbf I;R)]}
          {\mathbb E_{\mathbf I\sim\mathsf P}[\OPT(\mathbf I)]}.
\]

\begin{proposition}[Distribution-free stochastic certificate]
\label{prop:stochastic-certificate}
For every exogenous law in Definition~\ref{def:stochastic-overlay},
\[
 \mathbb E_{\mathbf I,R}[\DARC(\mathbf I;R)]
 \geq
 \Gamma(\boldsymbol\delta)
 \mathbb E_{\mathbf I}[\OPT(\mathbf I)].
\]
Consequently, $\operatorname{BR}_{\mathsf P}(\DARC)\geq
\Gamma(\boldsymbol\delta)$ whether or not $\mathsf P$ is known to DARC.
\end{proposition}
\begin{proof}
Condition on $\mathbf I=I$.  The main theorem gives
\[
 \mathbb E_R[\DARC(I;R)]\geq\Gamma\OPT(I)
\]
pointwise.  Integrating both sides
with respect to $\mathsf P$ proves the claim.
\end{proof}

A policy knowing $\mathsf P$ may obtain a larger expected reward by updating
its posterior and optimizing the Bayesian objective; no universal
improvement follows merely from the existence of a prior.  Moreover, a
Bayes-optimal policy need not retain any pointwise competitive guarantee.
A safe hybrid can preserve DARC's cutoff matching and run an arbitrary
prior-aware residual policy on unused endpoints afterward.  Nonnegative
residual reward leaves the pointwise $\Gamma$ certificate intact.

The order of sampling in Definition~\ref{def:stochastic-overlay} is essential.
If a future arrival kernel reacts to realized actions, then the environment is
a controlled or adaptive process rather than a random oblivious input, and
the present theorem does not apply.

\subsection{AI-assisted revision record}
\label{app:ai-revision}

For this revision, OpenAI Codex, identifying its model as belonging to the
GPT-6 family, assisted with proof formulation and checking of the bounded-cap
and current-observation extensions, as well as editing and packaging.  The
exact serving revision was not exposed in the working session and is not
inferred here.  In summary, the revision request and retained constraints
were: ``For the statement that
the proof does not establish the matching upper bound on a restricted
domain, what happens at finite $H$?  Could knowing the whole value-decay
path in advance be challenged?  Supplement these two parts, preserve the
main conclusions and setup, and change the submission ID to 3301.''
The original Chinese request and the revision scope are reproduced in
\texttt{revision\_record\_3301.txt}, included in the source and supplementary
archives.  Checks covered the floor-class induction, policy-dependent
conditioning and demand identities, and the service-time witness under a
certified retention envelope.  The original core model, theorem, and
experimental programs were retained.  No new empirical result is asserted
for these extensions.  The authors remain responsible for reviewing the
arguments and all submitted claims.

% END sections/supplementary_information

% BEGIN sections/supplementary_experiments
\section{Additional Experimental Details}
\label{app:experiments}

\subsection{Implementation and instance generation}

All stages and vertex identifiers are zero-indexed in code and one-indexed in
the paper.  The implementation stores an edge by its supply endpoint, demand
endpoint, demand-arrival stage, arrival weight, and the complete trajectory
revealed with that edge.  Instance validation rejects negative or nonfinite
weights.  Instances for the main theorem use the public exact path; separate robustness
instances permit a revealed edge-specific path no worse than that schedule.

Maximum-weight matching uses a deterministic $O(n^3)$ shortest-augmenting-path
Hungarian implementation.  Rectangular graphs are padded with zero-weight
dummy vertices.  An independent exponential-time enumerator checks the
solver on small matrices.  A second dynamic program enumerates every feasible
stage matching and match time on tiny retained-demand instances; this verifies
the union-graph characterization of OPT independently of the production
solver.

For each random instance, demand is balanced across the $T$ stages and then
permuted.  Every possible supply--demand edge is present independently at the
specified density, with one edge added if a demand vertex would otherwise be
isolated.  Uniform weights lie in $[1,10]$.  Lognormal weights have log-mean
$0.5$ and log-standard-deviation 1, clipped to $[0.05,50]$.  In the
edge-specific robustness condition, each revealed transition factor is sampled
uniformly between the public $\delta_t$ and one.  The exact nonstationary
condition varies one-step loss linearly around the requested base loss and
clips the resulting schedule to $[0,1]$.

Every cell/replication seed is the first 64 bits of a SHA-256 digest of the
master seed and all design labels.  The paper profile uses seed 20260712 and 12
replications per main cell.  The configuration also varies supply size over
$\{20,50,100\}$ and density over $\{.05,.1,.2,.4,.8\}$; no material theorem
violation appears in these diagnostics.

\begin{table}[!t]
\centering
\small
\begin{tabular}{lrl}
\toprule
Audit & Count & Outcome\\
\midrule
Unit tests & 11 & all passed\\
Random instances & 2,064 & no DARC violation\\
Dynamic-schedule DP & 3,055 & zero mismatch\\
Exhaustive instances & 3,055 & no bound violation\\
Hungarian comparisons & all tiny & zero mismatch\\
Hard-suffix scale & $10^4$ & gap $\leq4.29\cdot10^{-5}$\\
Abel certificate & 2 profiles & error $\leq1.11\cdot10^{-16}$\\
\bottomrule
\end{tabular}
\caption{Implementation and theorem audits.}
\label{tab:audit}
\end{table}

\subsection{Policy comparisons}

\begin{figure*}[tp]
  \centering
  \includegraphics[width=.95\textwidth]{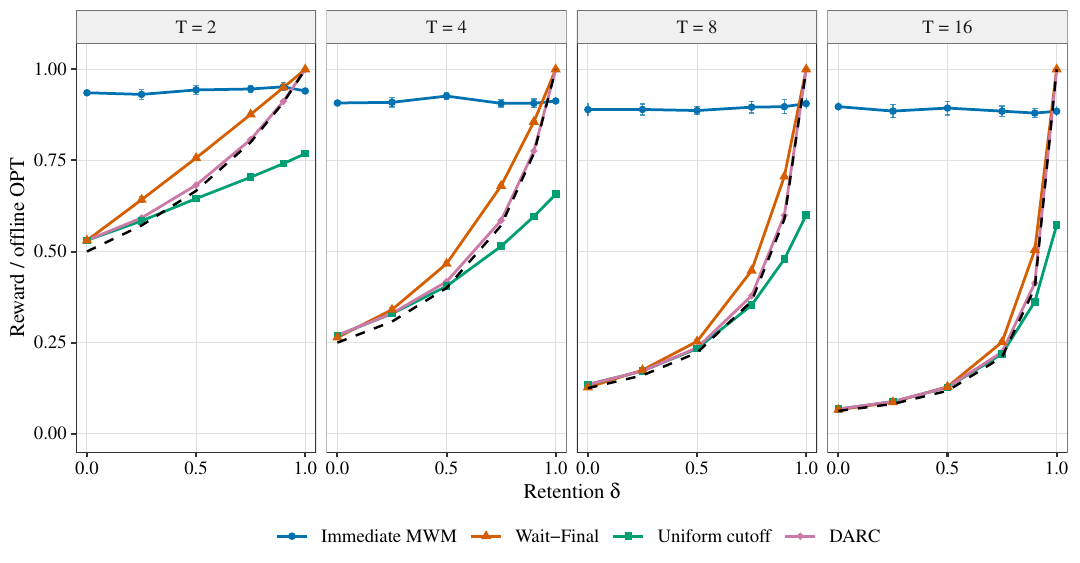}
  \caption{Mean reward relative to offline OPT on homogeneous, uniform-weight
  random graphs.  The black dashed curve is the DARC guarantee.}
  \label{fig:all-baselines}
  \Description{Policy comparisons on the existing homogeneous uniform-weight random instances, with the analytical DARC guarantee shown as a dashed curve.}
\end{figure*}

Figure~\ref{fig:all-baselines} reports the full homogeneous uniform-weight
slice.  Error bars are 95\% intervals for variation across synthetic
instances; cutoff randomness is integrated exactly.  Immediate-MWM performs
well because independently generated batches rarely implement the
shared-prefix adversarial tradeoff.  Wait-Final improves sharply with
retention, while a uniform cutoff follows DARC closely under homogeneous
decay but does not use the known nonstationary schedule.

\begin{figure*}[tp]
  \centering
  \includegraphics[width=.84\textwidth]{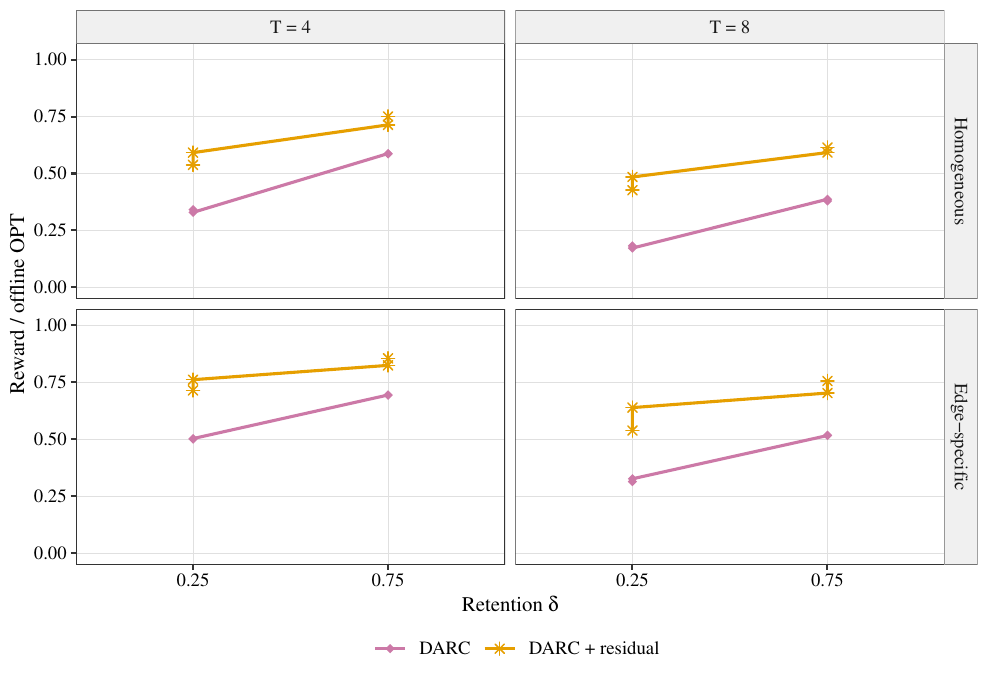}
  \caption{Core DARC and DARC+Residual on the dedicated diagnostic grid.  Each
  point shows an exact policy expectation; small offsets distinguish uniform
  and lognormal weight conditions.}
  \label{fig:residual}
  \Description{Comparison of core DARC and its residual-capacity extension on the existing uniform and lognormal diagnostic instances.}
\end{figure*}

Core DARC intentionally stops after one matching.  The residual extension
preserves the cutoff matching and applies an exact active-set MWM at every
later stage on remaining capacity.  Figure~\ref{fig:residual} shows that the
extra actions create substantial descriptive gains under both exact known
decay and the heterogeneous robustness condition.  No stronger worst-case
ratio is inferred.

\subsection{Tightness diagnostics}

\paragraph{A finite-scale shared-prefix family.}
This is the detailed finite-scale diagnostic for the shared-prefix
adversarial pair highlighted in the main paper.  Consider two stages and one
supply vertex.  The shared first-stage history contains an edge of value one
and reveals its complete path $(1,\delta)$.  At stage two, either no new edge
arrives, or a new edge of value $H>1$ arrives.  Thus the two continuations are
indistinguishable when the policy decides whether to commit in stage one,
despite exact trajectory knowledge.  Put probabilities
\[
 q_0=\frac{H-1}{H-\delta},\qquad
 q_1=\frac{1-\delta}{H-\delta}
\]
on the empty and hard continuations.  Committing immediately and waiting each
earn expected reward exactly one.  Hence every mixture of these two
undominated actions has the Yao ratio
\[
 \rho_H=\frac{\E[\mathrm{ALG}]}{\E[\OPT]}
 =\frac{H-\delta}{H(2-\delta)-1}.
\]
Directly equalizing the two branch ratios gives the same value, with optimal
commitment probability
$x_H=H(1-\delta)/[H(2-\delta)-1]$; therefore $\rho_H$ is the exact minimax
ratio of this finite two-input family.  It decreases to
$1/(2-\delta)$ as $H\to\infty$.  This calculation does not characterize every
globally bounded input class; it isolates the finite scale separation used by
the unrestricted impossibility theorem.

\begin{figure*}[tp]
  \centering
  \includegraphics[width=\textwidth]{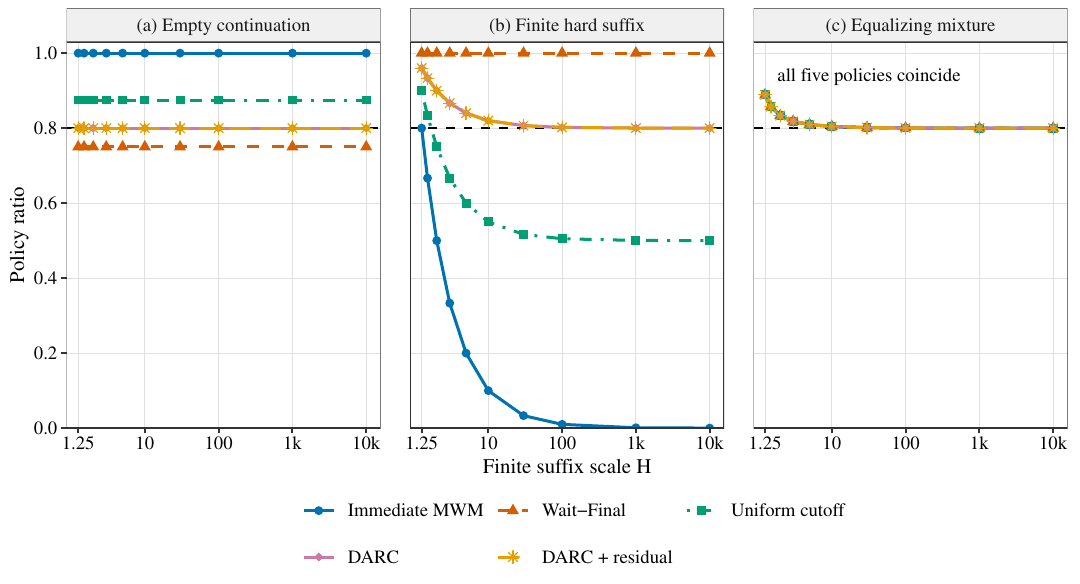}
  \caption{Finite-scale shared-prefix diagnostic at $\delta=.75$.  The two
  branches share the complete stage-one history.  The dashed horizontal line
  is the unrestricted ratio $\Gamma=.8$; the equalizing-mixture panel plots
  the ratio of expected policy reward to expected OPT.}
  \label{fig:finite-shared-prefix}
  \Description{The two fixed shared-prefix branches at retention 0.75 and their equalizing mixture, compared with the unrestricted guarantee 0.8.}
\end{figure*}

Figure~\ref{fig:finite-shared-prefix} evaluates five policies on both branches
and under the equalizing mixture.  At $\delta=.75$, the exact minimax values
for $H=10,100,10^4$ are $.804348,.800403,.800004$, respectively, versus the
limit $\Gamma=.8$.  Core DARC and DARC+Residual coincide on this rank-one
gadget only; no such identity is assumed on general matching instances.

\begin{figure*}[tp]
  \centering
  \begin{minipage}[t]{.60\textwidth}
    \centering
    \includegraphics[width=\linewidth]{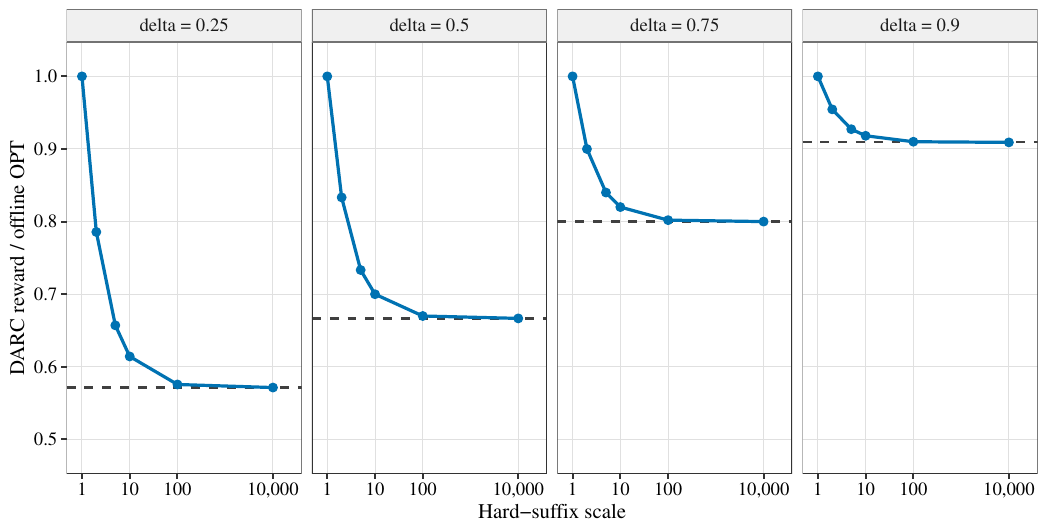}
  \end{minipage}\hfill
  \begin{minipage}[t]{.34\textwidth}
    \centering
    \includegraphics[width=\linewidth]{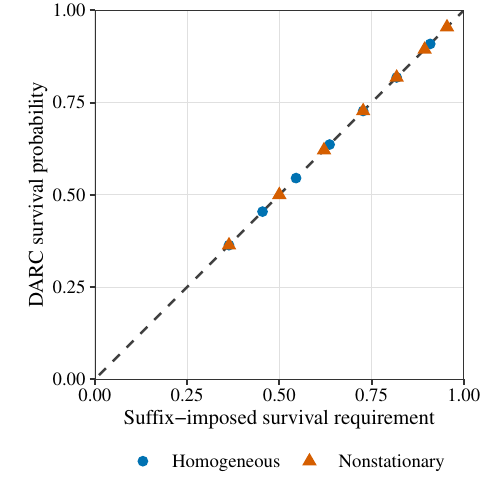}
  \end{minipage}
  \caption{Tightness certificates.  (a) Two-stage DARC ratio as suffix scale
  grows; dashed lines are $1/(2-\delta)$.  (b) DARC survival probabilities
  equal the suffix-imposed requirements in the Abel certificate.}
  \label{fig:tightness-certificates}
  \Description{Two-stage ratios approach their analytical limits as suffix scale grows; the eight-stage survival probabilities equal the requirements of the Abel certificate.}
\end{figure*}

For every tested exact schedule and arrival stage, a one-edge path instance
gave DARC value exactly $\Gamma$ up to floating-point precision.  The
two-stage common-prefix instance in Figure~\ref{fig:tightness-certificates}(a) approaches
the analytical bound as the future edge is scaled.  This is a direct
finite-scale check of the base case of the upper construction, not a numerical
proof of the recursive theorem.

The multi-stage certificate instead evaluates the exact survival probabilities
of DARC along an eight-stage spine.  Figure~\ref{fig:tightness-certificates}(b)
plots them against $\Gamma/\Gamma_{t:T}$, the lower survival mass imposed by a
hard suffix at stage $t$.  Equality holds for homogeneous and nonstationary
exact schedules; substituting these values into the Abel expression reproduces
$\Gamma$ to machine precision.

\subsection{Reproduction}

The script\\
\path{scripts/run_retained_matching_experiments.py}\\
reads the
checked-in JSON design, runs the unit and exhaustive audits, writes raw and
summary CSV files, and invokes the plotting script.  The Python implementation
requires only NumPy; plots use R, ggplot2, scales, and Ghostscript.  The
results directory contains the exact command, environment snapshot, test
output, elapsed time, and SHA-256 manifest.  Running with profile
\texttt{paper} regenerates every reported number and figure; profile
\texttt{smoke} provides a two-replication fast check.

% END sections/supplementary_experiments

% END supplement_body

\end{document}